\documentclass[10pt]{amsart}

\usepackage{amsmath,amssymb,amsthm}
\usepackage{indentfirst,color}
\usepackage[colorlinks,citecolor=red,linkcolor=blue,urlcolor=cyan]{hyperref}

\numberwithin{equation}{section}

\theoremstyle{plain}%
\newtheorem{theorem}{Theorem}[section]%
\newtheorem{lemma}[theorem]{Lemma}%
\theoremstyle{definition}
\newtheorem{definition}[theorem]{Definition}%
\theoremstyle{remark}%
\newtheorem{remark}{Remark}[section]%

\newcommand{\BB}{{\mathbb{B}}}%
\newcommand{\CC}{{\mathbb{C}}}%
\newcommand{\NN}{{\mathbb{N}}}%
\newcommand{\RR}{{\mathbb{R}}}%

\newcommand{\calG}{{\mathcal{G}}}%
\newcommand{\calH}{{\mathcal{H}}}%
\newcommand{\calI}{{\mathcal{I}}}%
\newcommand{\calO}{{\mathcal{O}}}%
\newcommand{\frakm}{\mathfrak{m}}%

\newcommand{\Id}{{\textup{Id}}}%
\newcommand{\one}{{\textup{\bf{1}}}}%
\newcommand{\supp}{{\textup{supp}\,}}%
\newcommand{\loc}{{\textup{loc}}}%
\newcommand{\Nak}{{\textup{Nak}}}%

\newcommand{\inner}[1]{\langle#1\rangle}%
\newcommand{\ddbar}{\sqrt{-1}\partial\bar{\partial}}%
\newcommand{\dwdbar}[1]{\sqrt{-1}\partial#1\wedge\bar{\partial}#1}%

\newcommand{\pd}{\partial}%
\newcommand{\eps}{\varepsilon}%
\renewcommand{\geq}{\geqslant}%
\renewcommand{\leq}{\leqslant}%

\begin{document}

\title[Optimal $L^2$ Extensions of Openness Type]{Optimal $L^2$ extensions of openness type II}

\author{Wang Xu}
\address{School of Mathematics, Sun Yat-sen University, Guangzhou 510275, China}
\email{xuwang@amss.ac.cn; xuwang6@mail.sysu.edu.cn}

\author{Xiangyu Zhou}
\address{Institute of Mathematics, AMSS, and Hua Loo-Keng Key Laboratory of Mathematics, Chinese Academy of Sciences, Beijing 100190, China}
\email{xyzhou@math.ac.cn}

\thanks{This research is supported by National Key R\&D Program of China (No.2021YFA1003100 and No.2024YFA1015200).}

\begin{abstract}
We prove an optimal $L^2$ extension theorem of openness type from the sublevel sets of a quasi-psh function, which generalizes our previous result. As an application, we obtain a global effectiveness result concerning the strong openness property of multiplier ideal sheaves on compact K\"ahler manifolds.
\end{abstract}



\maketitle

\section{Introduction}

Extending holomorphic functions or sections from a closed complex subvariety to the ambient complex manifold is an important problem in several complex variables and complex geometry. The Oka-Cartan extension theorem asserts the existence of holomorphic extensions on Stein manifolds, which is equivalent to Cartan's Theorem II. In \cite{OT1987}, Ohsawa and Takegoshi established their celebrated $L^2$ extension theorem, which gives holomorphic extensions with suitable $L^2$ control. Subsequently, there have been a lot of outstanding results about its various generalizations, refined versions and applications. In \cite{ZGZ}, Zhu-Guan-Zhou made a breakthrough to approach the optimal $L^2$ extension problem by introducing a method of undetermined functions with ODE. Remarkably, based on the work of \cite{ZGZ}, B{\l}ocki \cite{Blocki2013} and Guan-Zhou \cite{GuanZhou2012,GuanZhou2015CN,GuanZhou2015} further obtained $L^2$ extension theorems with optimal estimates. Nowadays, the (optimal) $L^2$ extension theorem has become a standard and powerful tool in several complex variables and complex geometry. For generalizations, applications and detailed discussions, we refer readers to Ohsawa's monograph \cite{OhsawaBook}, Zhou's survey \cite{Zh} and the references therein.\\

In \cite{XuZhouMA}, we studied a closely related but different kind of extension problem: let $M$ be a complex manifold, $S\subset M$ be an analytic subset and $E\to M$ be a Hermitian holomorphic vector bundle. Given an $L^2$ holomorphic section $f\in\Gamma(U,E)$ defined in some open neighborhood $U$ of $S$, find a holomorphic section $F\in\Gamma(M,E)$ so that $F|_S=f|_S$ and $\|F\|_{L^2(M)}$ is uniformly controlled by $\|f\|_{L^2(U)}$. To distinguish it from the usual $L^2$ extension problem as above, we called it the $L^2$ extension problem of \textbf{openness type}.

The well-known H\"ormander-Bombieri-Skoda theorem can be seen as an origin of the $L^2$ extension theorem of openness type (without explicit $L^2$ estimate), in which the analytic subset is a single point. In \cite{Blocki2014}, B{\l}ocki proved a sharp lower bound for the Bergman kernel $B_\Omega$ of a pseudoconvex domain $\Omega\subset\CC^n$:
$$ B_\Omega(z) \geq \frac{1}{e^{-2na}\textup{Vol}(\{G_\Omega(\cdot,z)<a\})}, \quad z\in\Omega,a<0. $$
By the extremal property of Bergman kernels, this inequality is equivalent to an \textit{optimal} $L^2$ extension theorem of openness type, where the analytic subset is also a single point.\\

One of the main theorems in our previous article \cite{XuZhouMA} is the following \textbf{optimal} $L^2$ extension theorem of openness type, which unifies and generalizes a couple of results due to Jennane \cite{Jennane1978}, Demailly \cite{Demailly1982}, and B{\l}ocki \cite{Blocki2014}.

\begin{theorem}[see \cite{XuZhouMA}] \label{Thm:OptExt}
Let $(\Omega,\omega)$ be a weakly pseudoconvex K\"ahler manifold and $(E,h)$ a Hermitian holomorphic vector bundle over $\Omega$. Suppose there are quasi-psh functions $\varphi$ and $\psi<0$, continuous real $(1,1)$-forms $\rho$ and $\gamma\geq0$ on $\Omega$ such that
$$ \ddbar\varphi\geq\rho, \quad \ddbar\psi\geq\gamma \quad\text{and}\quad \sqrt{-1}\Theta(E,h) + (\rho+\gamma)\otimes\Id_E \geq_\Nak 0. $$
Given a constant $a<0$, let $\Omega_a:=\{z\in\Omega:\psi(z)<a\}$. Then for any holomorphic section $f\in\Gamma(\Omega_a,K_\Omega\otimes E)$ satisfying $\int_{\Omega_a} |f|_{\omega,h}^2e^{-\varphi} dV_\omega < +\infty$, there exists a holomorphic section $F\in\Gamma(\Omega,K_\Omega\otimes E)$ such that
\begin{equation} \label{Eq:Cond1}
	F|_{\Omega_a}-f \in \Gamma(\Omega_a, \calO(K_\Omega\otimes E)\otimes\calI(\varphi+\psi))
\end{equation}
and
\begin{equation} \label{Eq:Cond2}
	\int_\Omega |F|_{\omega,h}^2e^{-\varphi} dV_\omega \leq e^{-a} \int_{\Omega_a} |f|_{\omega,h}^2e^{-\varphi} dV_\omega.
\end{equation}
\end{theorem}

Here, $K_\Omega$ is the canonical line bundle of $\Omega$ and $\calI(\varphi+\psi)$ denotes the multiplier ideal sheaf associated to $\varphi+\psi$, i.e.
$$ \calI(\varphi+\psi)_x = \big\{ f_x\in\calO_x: |f|^2e^{-\varphi-\psi} \text{ is integrable near } x \big\}, \quad x\in\Omega. $$
If there exists a closed subset $S\subset\Omega_a$ such that $\calI(\varphi+\psi)_x \subset \frakm_x^{k+1}$ for any $x\in S$, then \eqref{Eq:Cond1} implies that $F$ coincides with $f$ up to order $k$ along $S$. That is why we interpret Theorem \ref{Thm:OptExt} as an $L^2$ extension theorem of openness type. Moreover, the uniform constant $e^{-a}$ in \eqref{Eq:Cond2} is optimal in the sense that it cannot be replaced by any smaller one, e.g. when $\Omega=\BB^n$, $\psi=2n\log|z|$, $\varphi=0$ and $(E,h)$ is trivial.

By letting $a\to+\infty$ in Theorem \ref{Thm:OptExt}, we can reprove an optimal $L^2$ extension theorem due to Guan-Zhou \cite{GuanZhou2015} and obtain an optimal jet $L^2$ extension theorem analogous to that of Hosono \cite{Hosono} (see Section 6 of \cite{XuZhouMA}). As another application, we prove an $L^2$ extension theorem showing that strictly positive curvature yields a sharper estimate (see Theorem 1.7 of \cite{XuZhouMA}), which subsequently leads to a quantitative characterization of Griffiths positivity (see \cite{LiuXuJFA}).

In Theorem \ref{Thm:OptExt}, since we require $\ddbar\psi\geq\gamma\geq0$, $\psi$ must be a \textbf{psh} function. Under this condition, we proved a concavity for certain minimal $L^2$ integrals which originates from \cite{{GuanZhouEff}} and then deduced the optimal estimate from the coarse one. Since any psh function on a compact complex manifold must be constant, Theorem \ref{Thm:OptExt} makes little sense for compact complex manifolds.\\

The main purpose of this article is to prove an optimal $L^2$ extension theorem of openness type in a more general setting, which allows $\psi$ to be a \textbf{quasi-psh} function. However, the concavity of minimal $L^2$ integrals is not available in general, because its proof heavily depends on the plurisubharmonicity of $\psi$ (see \cite[etc]{Guan2018arxiv, GuanMi, GuanMiYuan, XuZhouMA}). Therefore, we assemble the main ideas of previous studies and develop a proof that is applicable to the more general situation. In fact, the new proof is simpler than the old one.

We also want to introduce an extra multiplicative factor $e^{-\psi}c(\psi)$ in the $L^2$ estimate, where $c(t)>0$ is a function satisfying some technical conditions with some natural background. Such a function is named as a `\textit{gain}' in the literature (\cite{MV}). In this article, we consider two classes of gains:

\begin{definition}
(i) Given a constant $A\in\RR$, we denote by $\calG_A$ the class of all (not necessarily smooth) positive increasing functions $c(t)$ on $(-\infty,A)$ satisfying the following conditions:
\begin{equation} \label{Cond:c(t)}
	\varliminf_{t\to-\infty} c(t)e^{-t}>0, \quad c(A):=\lim_{t\to A}c(t)<+\infty, \quad \int_{-\infty}^Ac(t)dt <+\infty.
\end{equation}

(ii) Given constants $A\in\RR\cup\{+\infty\}$ and $T\in(-\infty,A)$, we denote by $\calG_{A,T}$ the class of all positive smooth functions $c(t)$ on $(-\infty,A)$ such that
$$ c'\geq0 \text{ on } (-\infty,T), \quad c'<0 \text{ and } (\log c)''<0 \text{ on } (T,A), $$
and the three conditions in \eqref{Cond:c(t)} also hold.

If $A=+\infty$, then $\int_{-\infty}^Ac(t)dt <+\infty$ forces $c(A)=0$, and we shall further require that the double integral $\int_t^\infty (\int_{\tau_1}^\infty c(\tau_2)d\tau_2)d\tau_1$ is convergent.
\end{definition}

The purpose of each condition imposed on gains will be clear later. The simplest example of gain in $\calG_A$ is $c(t)=e^t$. A typical example of gain in $\calG_{A,T}$ is
\begin{equation} \label{c(t)}
	c(t) = \frac{e^t}{(1+e^{t/m})^{m+\eps}}
\end{equation}
with $m,\eps>0$ and $T=m\log(m/\eps)$. Notice that, when proving the concavity of minimal $L^2$ integrals with gains, it is crucial that the gain must be increasing (see \cite[etc]{Guan2018arxiv, GuanMi, GuanMiYuan}, our $c(t)$ corresponds to their $c(-t)e^t$). However, the gains in class $\calG_{A,T}$ are only increasing on $(-\infty,T)$.\\

The main theorem of this article is as follows.

\begin{theorem} \label{Thm:NewOptExt}
Let $(\Omega,\omega)$ be a weakly pseudoconvex K\"ahler manifold and $(E,h)$ a Hermitian holomorphic vector bundle over $\Omega$. Let $\varphi$ and $\psi<A$ be two quasi-psh functions on $\Omega$, where $A\in\RR\cup\{+\infty\}$.
Assume that there exist a constant $\delta>0$ and two continuous real $(1,1)$-forms $\gamma_1,\gamma_2$ on $\Omega$ such that
\begin{align*}
\ddbar(\varphi+\psi)\geq\gamma_1, & \quad \sqrt{-1}\Theta(E,h)+\gamma_1\otimes\Id_E\geq_\Nak 0, \\
\ddbar(\varphi+(1+\delta^{-1})\psi)\geq\gamma_2, & \quad \sqrt{-1}\Theta(E,h)+\gamma_2\otimes\Id_E\geq_\Nak 0.
\end{align*}
Given a constant $a<A$ and a gain $c(t)>0$ on $(-\infty,A)$, we assume that
\begin{itemize}
	\item[(i)] $A<+\infty$ and $c\in\calG_A$; or
	\item[(ii)] $c\in\calG_{A,T}$, $a\leq T$ and $\delta \leq \lim_{t\to A} \frac{c(t)}{-c'(t)}$.
\end{itemize}
Let $\Omega_a=\{\psi<a\}$. Then for any holomorphic section $f\in\Gamma(\Omega_a,K_\Omega\otimes E)$ satisfying
$$ \int_{\Omega_a} |f|_{\omega,h}^2e^{-\varphi-\psi}c(\psi) dV_\omega < +\infty, $$
there exists a holomorphic section $F\in\Gamma(\Omega,K_\Omega\otimes E)$ such that
$$ F|_{\Omega_a}-f \in \Gamma(\Omega_a,\calO(K_\Omega\otimes E)\otimes\calI(\varphi+\psi)) $$
and
\begin{equation*}
	\int_\Omega |F|_{\omega,h}^2 e^{-\varphi-\psi}c(\psi)dV_\omega \leq \frac{\delta c(A) + \int_{-\infty}^A c(t)dt}{\int_{-\infty}^ac(t)dt} \int_{\Omega_a} |f|_{\omega,h}^2 e^{-\varphi-\psi}c(\psi) dV_\omega.
\end{equation*}
\end{theorem}

\begin{remark}
If $\ddbar\varphi\geq\rho$, $\ddbar\psi\geq\gamma\geq0$ and $\sqrt{-1}\Theta(E,h) + (\rho+\gamma) \otimes \Id_E \geq_\Nak 0$, then the curvature conditions in Theorem \ref{Thm:NewOptExt} can be satisfied with arbitrarily small $\delta$. Under these stronger curvature assumptions, by letting $\delta\searrow0$, the case (i) with $c(t)\equiv e^t$ reduces to Theorem \ref{Thm:OptExt}.
\end{remark}

\begin{remark}
The uniform constant ${(\delta c(A) + \int_{-\infty}^A c(t)dt)}/{\int_{-\infty}^ac(t)dt}$ in Theorem \ref{Thm:NewOptExt} is optimal in the sense that it cannot be replaced by any smaller one. Examples will be given in Section \ref{Sec:Optimal}.
\end{remark}

\begin{remark}
For $c\in\calG_{A,T}$, since $(\frac{c'}{c})'=(\log c)''<0$ on $(T,A)$, it is clear that the limit $\lim_{t\to A}\frac{c(t)}{-c'(t)}$ always exists. Notice that, for $c(t)$ defined by \eqref{c(t)}, we have
$$ \frac{c(t)}{-c'(t)} = \frac{m(1+e^{t/m})}{\eps e^{t/m}-m} \geq \frac{m}{\eps}, \quad \forall t>T. $$
\end{remark}

\begin{remark}
In Theorem \ref{Thm:NewOptExt}, $he^{-\varphi-\psi}$ and $he^{-\varphi-(1+\delta^{-1})\psi}$ can be regarded as \textit{singular} Hermitian metrics on $E$. In general, on a holomorphic \textit{vector} bundle, we cannot always define the Chern curvature of a singular Hermitian metric. Instead, we impose positivity conditions on $\sqrt{-1}\Theta(E,h)+\gamma_\bullet\otimes\Id_E$.
In the case of a holomorphic \textit{line} bundle, the situation is simpler: with $\gamma_1=\gamma_2=-\sqrt{-1}\Theta(E,h)$, we can simplify the curvature conditions as
\begin{equation*}\begin{cases}
\sqrt{-1}\Theta(E,h)+\ddbar(\varphi+\psi)\geq0, \\ \sqrt{-1}\Theta(E,h)+\ddbar(\varphi+(1+\delta^{-1})\psi)\geq0.
\end{cases}\end{equation*}
\end{remark}

Now we give an application of Theorem \ref{Thm:NewOptExt} to the \textbf{strong openness property} of multiplier ideal sheaves. Recall that for a holomorphic function $f$ and a quasi-psh function $\phi$ defined on $U$, if $|f|^2e^{-\phi}$ is integrable near $x\in U$, then there exists a constant $\eps>0$ (possibly depending on $f$ and $\phi$) such that $|f|^2e^{-(1+\eps)\phi}$ remains integrable near $x$. This property was conjectured by Demailly and later proved by Guan-Zhou \cite{GuanZhouSOC}. Furthermore, Guan-Zhou \cite{GuanZhouEff} and Guan \cite{Guan2019} also obtained effective estimates for $\eps$. Here, ``effectiveness" means a uniform constant $\eps$ which is independent of $f$ and $\phi$ under some natural condition. Based on the above effectiveness results and using Theorem \ref{Thm:NewOptExt}, we can establish a \textit{global} effectiveness result concerning the strong openness property on \textit{compact} K\"ahler manifolds.

\begin{theorem} \label{Thm:GlobalEff}
Let $X$ be a compact K\"ahler manifold and let $(L,h)$ be a Hermitian holomorphic line bundle over $X$. Assume that $\varphi$ and $\psi<0$ are quasi-psh functions on $X$ such that
$$ \sqrt{-1}\Theta(L,h)+\ddbar(\varphi+\psi)\geq0 \quad\text{and}\quad \sqrt{-1}\Theta(L,h)+\ddbar(\varphi+\kappa\psi)\geq0 $$
for some constant $\kappa>1$. Let $f\in\Gamma(X,K_X\otimes L)$ be a holomorphic section satisfying
$$ \int_X |f|_h^2e^{-\varphi-\psi} < +\infty, $$
and let
$$ \alpha_0 := \sup\left\{ p\in(0,\kappa]: \int_X|f|_h^2e^{-\varphi-p\psi} < +\infty \right\}. $$
If $\alpha_0<\kappa$, then
$$ \alpha_0-1 \geq \frac{(\kappa-1)I_0}{ \kappa(\int_X|f|_h^2e^{-\varphi-\psi} - \int_X|f|_h^2e^{-\varphi}) + I_0 } > 0, $$
where
\begin{equation*}
I_0 := \inf\left\{ \int_X|g|_h^2e^{-\varphi}: \begin{aligned} g & \in\Gamma(X,K_X\otimes L) \\
\int_X |g-f|_h^2 e^{-\varphi-(\alpha_0+\eps)\psi} & < +\infty \text{ for some }\eps>0 \end{aligned} \right\}.
\end{equation*}
\end{theorem}

The prototype of the above theorem comes from Berndtsson \cite{Berndtsson2020}, where he proved $\alpha_0>1$ (in the case that $\sqrt{-1}\Theta(L,h)\geq0$ and $\varphi\equiv0$) by using the so-called complex Brunn-Minkowski theory. Since $X$ is compact, his result is also a consequence of the strong openness property proved by Guan-Zhou \cite{GuanZhouSOC}. Here, we obtain an effective estimate for $\alpha_0-1$ by using Theorem \ref{Thm:NewOptExt} and the ideas of Guan-Zhou \cite{GuanZhouEff} and Guan \cite{Guan2019}.\\

The rest of the article is organized as follows: in Section \ref{Sec:Proof}, we prove Theorem \ref{Thm:NewOptExt} based on a technical result whose proof will be given later on; in Section \ref{Sec:SOC}, we prove Theorem \ref{Thm:GlobalEff};  in Section \ref{Sec:Prep}, we collect some preparatory results used for the proof of the technical result; in Section \ref{Sec:Existence}, we prove the technical result used in the proof of the main theorem; in Section \ref{Sec:Optimal}, we give examples showing that the estimate provided in the main theorem is optimal.

\section{The proof of the main theorem} \label{Sec:Proof}

As in the case of Theorem \ref{Thm:OptExt}, the proof of Theorem \ref{Thm:NewOptExt} relies on an $L^2$ existence theorem of openness type. Let us recall some auxiliary functions introduced by Guan-Zhou \cite{GuanZhou2015}. Given constants $a\in\RR$ and $b\in\RR_+$, we define
$$ v_{a,b}(t) := \int_{-\infty}^t \left( \int_{-\infty}^{\tau_1} \frac{1}{b}\one_{(a-b,a)} d\tau_2 \right) d\tau_1
+ \left(a-\frac{b}{2}\right) $$
and
$$ \chi_{a,b}(t) := 1 - v_{a,b}'(t) = 1 - \int_{-\infty}^t \frac{1}{b}\one_{(a-b,a)} d\tau. $$
Then $v_{a,b}(t)$ and $\chi_{a,b}(t)$ are continuous functions on $\RR$ satisfying the following properties:
\begin{itemize}
	\item $0\leq\chi_{a,b}(t)\leq1$ and $v_{a,b}(t)\geq t$ for all $t\in\RR$;
	\item $\chi_{a,b}(t)\equiv1$ and $v_{a,b}(t)\equiv a-b/2$ for $t\leq a-b$;
	\item $\chi_{a,b}(t)\equiv0$ and $v_{a,b}(t)\equiv t$ for $t\geq a$.
\end{itemize}

\begin{theorem} \label{Thm:Existence}
Let $\Omega$, $E$, $\varphi$, $\psi<A$, and $\delta>0$ be the same as in Theorem \ref{Thm:NewOptExt}.
Given constants $a<A$, $b>0$ and a gain $c(t)>0$ on $(-\infty,A)$, we assume that
\begin{itemize}
	\item[(i)] $A<+\infty$ and $c\in\calG_A$; or
	\item[(ii)] $c\in\calG_{A,T}$ and $\delta\leq \lim_{t\to A}\frac{c(t)}{-c'(t)}$.
\end{itemize}
Let $\Omega_a=\{\psi<a\}$. Then for any holomorphic section $f\in\Gamma(\Omega_a,K_\Omega\otimes E)$ such that
$$ \int_{\{a-b<\psi<a\}} |f|_{\omega,h}^2e^{-\varphi} dV_\omega < +\infty $$
and
$$ \int_{D\cap \Omega_a} |f|_{\omega,h}^2e^{-\varphi} dV_\omega < +\infty \quad\text{for any}\quad D\Subset\Omega, $$
there exists a holomorphic section $F\in\Gamma(\Omega,K_\Omega\otimes E)$ with
$$ F|_{\Omega_a}-f \in \Gamma(\Omega_a,\calO(K_\Omega\otimes E) \otimes \calI(\varphi+\psi)) $$
and
\begin{align*}
	&\, \int_\Omega |F-\chi_{a,b}(\psi)f|_{\omega,h}^2 e^{-\varphi-\psi}c(v_{a,b}(\psi)) dV_\omega \\
	\leq &\, \frac{1}{b} \left(\delta c(A) + \int_{a-b/2}^Ac(t)dt\right) \int_{\{a-b<\psi<a\}} |f|_{\omega,h}^2e^{-\varphi-\psi} dV_\omega.
\end{align*}
\end{theorem}

The essential idea of the proof of Theorem \ref{Thm:Existence} was contained in Guan-Zhou's article \cite{GuanZhou2015} on optimal $L^2$ extensions. When $\ddbar\varphi\geq\rho$, $\ddbar\psi\geq\gamma\geq0$ and $\sqrt{-1}\Theta(E,h) + \big(\rho+\gamma\big) \otimes \Id_E \geq_\Nak 0$, by letting $\delta\searrow0$, Theorem \ref{Thm:Existence} reduces to Theorem 6.1 in \cite{XuZhouMA}. The lengthy and technical proof of Theorem \ref{Thm:Existence} will be left to Section \ref{Sec:Existence}.

In \cite{XuZhouMA}, we proved Theorem \ref{Thm:OptExt} by using a coarse estimate (\cite[Theorem 3.1]{XuZhouMA}) and a concavity for certain minimal $L^2$ integrals (\cite[Theorem 5.2]{XuZhouMA}). Although the concavity of minimal $L^2$ integrals in various settings has been studied intensely (see \cite[etc]{Guan2018arxiv, GuanMi, GuanMiYuan}), such a concavity property is not available for general \textit{quasi-psh} $\psi$, so the arguments in \cite{XuZhouMA} break down.

Fortunately, we may assemble the main ideas of previous studies and develop a new proof which is independent of the concavity. For future use, we summarize the key part of the proof as a separate theorem.

\begin{theorem} \label{Thm:Abstract}
Let $(\Omega,dV)$ be a complex manifold and $(E,h)$ a Hermitian holomorphic vector bundle over $\Omega$. Let $\varphi$ and $\psi<A$ be quasi-psh functions on $\Omega$, where $A\in\RR\cup\{+\infty\}$. Let $c(t)>0$ be a measurable function on $(-\infty,A)$ such that $\int_{-\infty}^Ac(t)dt < +\infty$ and $e^{-\psi}c(\psi)$ is locally bounded from below by some positive constant. For each $t\leq A$, we define $\Omega_t:=\{z\in\Omega:\psi(z)<t\}$ and
$$ \calH_t := \left\{ g\in\Gamma(\Omega_t,E): \|g\|^2 = \int_{\Omega_t} |g|_h^2 e^{-\varphi-\psi}c(\psi) dV < +\infty \right\}. $$

Let $a<A$ be a constant. Assume that $c(t)$ is increasing on $(-\infty,a]$ and there exists a constant $\kappa\geq0$ such that for any $t\leq a$, any $\eps>0$ and any $g\in\calH_t$, there is a holomorphic section $G\in\calH_A$ satisfying
$$ G|_{\Omega_t}-g \in \Gamma(\Omega_t, \calO(E)\otimes \calI(\varphi+\psi)) $$
and
$$ \int_\Omega |G-\chi_{t,\eps}(\psi)g|_h^2 e^{-\varphi-\psi}c(\psi) dV \leq \frac{\kappa+\int_{t-\eps/2}^Ac(\tau)d\tau}{\eps} \int_{\{t-\eps<\psi<t\}} |g|_h^2 e^{-\varphi-\psi} dV. $$
Then for any $f\in\calH_a$, there exists a holomorphic section $F\in\calH_A$ such that
$$ F|_{\Omega_a}-f \in \Gamma(\Omega_a, \calO(E)\otimes \calI(\varphi+\psi)) $$
and
$$ \int_\Omega |F|_h^2 e^{-\varphi-\psi}c(\psi) dV \leq \frac{\kappa + \int_{-\infty}^Ac(\tau)d\tau}{\int_{-\infty}^ac(\tau)d\tau} \int_{\Omega_a} |f|_h^2 e^{-\varphi-\psi}c(\psi) dV. $$
\end{theorem}

\begin{proof}
Since $e^{-\varphi}$ and $e^{-\psi}c(\psi)$ are locally bounded from below by some positive constants, it is clear that $\calH_t$ are Hilbert spaces.

By assumptions, given $f\in\calH_a$, there exists an $\widetilde{F}\in\calH_A$ satisfying
$$ \widetilde{F}|_{\Omega_a}-f \in \Gamma(\Omega_a, \calO(E)\otimes \calI(\varphi+\psi)). $$
For each $t\leq A$, let $F_t\in\calH_t$ be the unique element with minimal norm such that
\begin{equation} \label{Eq:Ft}
	F_t-\widetilde{F}|_{\Omega_t} \in \Gamma(\Omega_t,\calO(E)\otimes\calI(\varphi+\psi)).
\end{equation}
Since $\Gamma(\Omega_t,\calO(E)\otimes\calI(\varphi+\psi))$ is closed with respect to the topology of compact convergence, such a minimal element always exists.

We set $I(t):=\|F_t\|_{\calH_t}^2$, and then $I(t)\geq0$ is an increasing function on $(-\infty,A]$. Similar to \cite[Proposition 5.1]{XuZhouMA}, $I(t)$ is left continuous and $\lim_{t\to-\infty}I(t)=0$. In particular, $I(t)$ is a lower semi-continuous function.

Let $t\leq a$ be fixed for the moment. By assumptions and the fact that $c(\tau)$ is increasing on $(-\infty,a]$, for any $\eps>0$, there exists an $f_\eps\in\calH_A$ such that
$$ f_\eps|_{\Omega_t}-F_t \in \Gamma(\Omega_t,\calO(E)\otimes \calI(\varphi+\psi)) $$
and
$$ \int_\Omega |f_\eps-\chi_{t,\eps}(\psi)F_t|_h^2 e^{-\varphi-\psi}c(\psi) dV \leq \frac{C_{t,\eps}}{\eps} \int_{\{t-\eps<\psi<t\}} |F_t|_h^2 e^{-\varphi-\psi}c(\psi) dV, $$
where
$$ C_{t,\eps} := \frac{\kappa + \int_{t-\eps/2}^Ac(\tau)d\tau}{c(t-\eps)}. $$
Since $f_\eps-\widetilde{F}\in\calH_A$ and $e^{-\psi}c(\psi)$ is locally bounded from below by some positive constant, we know $f_\eps-\widetilde{F} \in \Gamma(\Omega,\calO(E)\otimes \calI(\varphi))$. Since $\calI(\varphi+\psi)_x = \calI(\varphi)_x$ for any $x\notin\Omega_t$ (using the strong openness property and H\"older's inequality), it follows that
\begin{equation} \label{Eq:feps}
	f_\eps - \widetilde{F} \in \Gamma(\Omega,\calO(E)\otimes \calI(\varphi+\psi)).
\end{equation}

For simplicity, we set $d\mu:=e^{-\varphi-\psi}c(\psi) dV$. By Minkowski's inequality and the fact that $\chi_{t,\eps}(\tau)\equiv1$ for $\tau\leq t-\eps$, we have
\begin{align*}
	&\, \left( \int_\Omega |f_\eps-\one_{\Omega_t}F_t|_h^2 d\mu \right)^{1/2} \\
	\leq &\, \left( \int_\Omega |f_\eps-\chi_{t,\eps}(\psi)F_t|_h^2 d\mu \right)^{1/2}
	+ \left( \int_\Omega |(\one_{\Omega_t}-\chi_{t,\eps}(\psi))F_t|_h^2 d\mu \right)^{1/2} \\
	\leq &\, \big(\sqrt{C_{t,\eps}/\eps} + 1\big) \left( \int_{\{t-\eps<\psi<t\}} |F_t|_h^2 d\mu \right)^{1/2}.
\end{align*}
By \eqref{Eq:Ft}, \eqref{Eq:feps} and the minimality of $F_t\in \calH_t$, it is clear that $(f_\eps|_{\Omega_t} - F_t) \perp F_t$ in the Hilbert space $\calH_t$, and then
$$ \int_{\Omega_t}|f_\eps|_h^2d\mu = \int_{\Omega_t}|f_\eps-F_t|_h^2d\mu + \int_{\Omega_t}|F_t|_h^2d\mu. $$
Consequently,
\begin{align*}
	\int_\Omega|f_\eps|_h^2d\mu & = \int_\Omega|f_\eps-\one_{\Omega_t}F_t|_h^2d\mu + \int_{\Omega_t}|F_t|_h^2d\mu \\
	& \leq \big(\sqrt{C_{t,\eps}/\eps} + 1\big)^2 \left(\int_{\Omega_t} |F_t|_h^2 d\mu - \int_{\Omega_{t-\eps}} |F_t|_h^2 d\mu\right) + \int_{\Omega_t}|F_t|_h^2d\mu.
\end{align*}
Since $F_\tau\in \calH_\tau$ are minimal and $I(\tau)=\|F_\tau\|_{\calH_\tau}^2$, the above inequality implies
$$ I(A) \leq \big(\sqrt{C_{t,\eps}/\eps} + 1\big)^2 \big( I(t)-I(t-\eps) \big) + I(t), $$
and then
$$ I(A) - I(t) \leq \big(\sqrt{C_{t,\eps}} + \sqrt{\eps}\big)^2 \frac{I(t)-I(t-\eps)}{\eps}. $$
Letting $\eps\to0^+$, we get
\begin{equation} \label{Eq:EstDer}
	I(A) - I(t) \leq \frac{\kappa + \int_{t}^Ac(\tau)d\tau}{c_*(t)} \varliminf_{\eps\to0^+} \frac{I(t)-I(t-\eps)}{\eps},
\end{equation}
where $c_*(t) := \lim_{\eps\to0^+} c(t-\eps)$, which might be strictly smaller than $c(t)$.

{\itshape To give insight into the uniform constant that appears in the final $L^2$-estimate, we deviate from the rigorous proof for the moment. If $c(t),I(t)$ are smooth and $I(a)<I(A)$, then the inequality \eqref{Eq:EstDer} is equivalent to
$$ \frac{d}{dt}\left( \log\big(\kappa+\int_t^Ac(\tau)d\tau\big) - \log\big(I(A)-I(t)\big) \right) \geq 0, \quad \forall t\leq a. $$
Since $\lim_{t\to-\infty}I(t)=0$, solving the above differential inequality, we get
$$ \frac{\kappa+\int_a^Ac(\tau)d\tau}{I(A)-I(a)} \geq \frac{\kappa+\int_{-\infty}^Ac(\tau)d\tau}{I(A)} \quad\Leftrightarrow\quad I(A) \leq \frac{\kappa + \int_{-\infty}^Ac(\tau)d\tau}{\int_{-\infty}^ac(\tau)d\tau} I(a). $$
However, the smoothness of $I(t)$ is not available in general.}

Motivated by this, we consider the following function on $(-\infty,A]$:
$$ J(t) := I(t) - \frac{\int_{-\infty}^tc(\tau)d\tau} {\kappa + \int_{-\infty}^Ac(\tau)d\tau} I(A). $$
Since $\int_{-\infty}^tc(\tau)d\tau$ is continuous in $t$ and $I(t)$ is lower semi-continuous, we know $J(t)$ is a lower semi-continuous function on $(-\infty,A]$. We shall prove $J(a)\geq0$ by contradiction:

Suppose $J(a)<0$. Then, by the lower semi-continuity of $J(t)$ and the fact that $\lim_{t\to-\infty}J(t)=0$, we can find $t_0\in(-\infty,a]$ such that $J(t_0) = \min_{(-\infty,a]} J < 0$. In particular, $J(t_0-\eps)\geq J(t_0)$ for any $\eps>0$. Consequently,
$$ \frac{\int_{t_0-\eps}^{t_0}c(\tau)d\tau} {\kappa + \int_{-\infty}^Ac(\tau)d\tau} I(A) \geq I(t_0)-I(t_0-\eps), \quad \forall\eps>0. $$
Dividing both sides by $\eps$ and letting $\eps\to0^+$, we get
$$ \frac{c_*(t_0)}{\kappa+\int_{-\infty}^Ac(\tau)d\tau}I(A) \geq \varliminf_{\eps\to0^+} \frac{I(t_0)-I(t_0-\eps)}{\eps}. $$
According to the inequality \eqref{Eq:EstDer},
$$ \varliminf_{\eps\to0^+} \frac{I(t_0)-I(t_0-\eps)}{\eps} \geq \frac{c_*(t_0)(I(A) - I(t_0))}{\kappa + \int_{-\infty}^Ac(\tau)d\tau - \int_{-\infty}^{t_0}c(\tau)d\tau}. $$
By direct computations, these two inequalities together imply
$$ I(t_0) \geq \frac{\int_{-\infty}^{t_0}c(\tau)d\tau} {\kappa + \int_{-\infty}^Ac(\tau)d\tau} I(A), $$
but this contradicts the assumption that $J(t_0)<0$.

Therefore, $J(a)\geq0$, and then
$$ \|F_A\|_{\calH_A}^2 = I(A) \leq \frac{\kappa + \int_{-\infty}^Ac(\tau)d\tau}{\int_{-\infty}^ac(\tau)d\tau} I(a) \leq \frac{\kappa + \int_{-\infty}^Ac(\tau)d\tau}{\int_{-\infty}^ac(\tau)d\tau} \|f\|_{\calH_a}^2. $$
As
$$ F_A|_{\Omega_a} - f = (F_A-\widetilde{F})|_{\Omega_a} + (\widetilde{F}|_{\Omega_a}-f) \in \Gamma(\Omega_a, \calO(E)\otimes \calI(\varphi+\psi)), $$
we see that $F_A\in\calH_A$ is the desired holomorphic extension.
\end{proof}

\begin{remark} \label{Rmk:Simpler}
In the above proof, we do not need to solve $\bar{\pd}$-equations on each sublevel set of $\psi$ (i.e. we do not need any analogue of \cite[Theorem 6.4]{XuZhouMA}) and the proof of the key inequality \eqref{Eq:EstDer} is somewhat simpler.
\end{remark}

Now, we are ready to prove our main theorem by assuming the truth of Theorem \ref{Thm:Existence} whose proof will be given in Section \ref{Sec:Prep} and Section \ref{Sec:Existence}.

\begin{proof}[\textbf{The proof of Theorem \ref{Thm:NewOptExt}}]
We shall apply Theorem \ref{Thm:Abstract} with $E$ replaced by $K_\Omega\otimes E$, and $c(t)$ replaced by a gain satisfying assumption (i) or (ii).

Notice that, $\inf_{(-\infty,t_0]}c(t)e^{-t}>0$ for any $t_0<A$: since $\varliminf_{t\to-\infty} c(t)e^{-t}>0$, there exists some constant $t_1\ll t_0$ such that $\inf_{(-\infty,t_1]}c(t)e^{-t}>0$; if $c\in\calG_A$, then $c(t)$ is increasing, and $c(t)e^{-t} \geq c(t_1)e^{-t_0} > 0$ for $t\in[t_1,t_0]$; if $c\in\calG_{A,T}$, then $c(t)$ is continuous, and $\min_{[t_1,t_0]}c(t)e^{-t} > 0$.

Since $\varphi$ and $\psi<A$ are upper semi-continuous, it follows that $e^{-\varphi}$ and $e^{-\psi}c(\psi)$ are locally bounded from below by some positive constants. Consequently,
$$ \calH_t := \left\{ g\in\Gamma(\Omega_t, K_\Omega\otimes E): \|g\|^2 = \int_{\Omega_t} |g|_{\omega,h}^2 e^{-\varphi-\psi}c(\psi) dV_\omega < +\infty \right\} $$
are Hilbert spaces, where $\Omega_t:=\{z\in\Omega:\psi(z)<t\}$.

Moreover, for any $t\leq a$, $\eps>0$ and $g\in\calH_t$, we have
$$ \int_{\{t-\eps<\psi<t\}} |g|_{\omega,h}^2e^{-\varphi} dV_\omega \leq \frac{\|g\|^2}{\inf_{[t-\eps,t]} c(\tau)e^{-\tau}} < +\infty $$
and
$$ \int_{D\cap\Omega_t} |g|_{\omega,h}^2e^{-\varphi} dV_\omega \leq \frac{\|g\|^2}{\inf_D c(\psi)e^{-\psi}} < +\infty \quad\text{for any}\quad D\Subset\Omega. $$
By assumptions, $c(\tau)$ is increasing on $(-\infty,a]$. Since $t\leq a$, $v_{t,\eps}(\tau)\equiv\tau$ on $[t,+\infty)$ and $\tau\leq v_{t,\eps}(\tau) \leq t$ on $(-\infty,t]$, we know $c(v_{t,\eps}(\psi)) \geq c(\psi)$. Then, by Theorem \ref{Thm:Existence}, there exists a holomorphic section $G\in\Gamma(\Omega,K_\Omega\otimes E)$ with
$$ G|_{\Omega_t}-g \in \Gamma(\Omega_t,\calO(K_\Omega\otimes E) \otimes \calI(\varphi+\psi)) $$
and
\begin{align*}
	&\, \int_\Omega |G-\chi_{t,\eps}(\psi)g|_{\omega,h}^2 e^{-\varphi-\psi}c(\psi) dV_\omega \\
	\leq &\, \int_\Omega |G-\chi_{t,\eps}(\psi)g|_{\omega,h}^2 e^{-\varphi-\psi}c(v_{t,\eps}(\psi)) dV_\omega \\
	\leq &\, \frac{1}{\eps} \left(\delta c(A) + \int_{t-\eps/2}^Ac(\tau)d\tau\right) \int_{\{t-\eps<\psi<t\}} |g|_{\omega,h}^2e^{-\varphi-\psi} dV_\omega.
\end{align*}
Since $\int_\Omega |\chi_{t,\eps}(\psi)g|_{\omega,h}^2 e^{-\varphi-\psi}c(\psi) dV_\omega \leq \|g\|^2$, it is clear that $G\in\calH_A$.

In summary, with $\kappa=\delta c(A)$, all the conditions of Theorem \ref{Thm:Abstract} are satisfied. Hence, Theorem \ref{Thm:NewOptExt} follows from a direct application of Theorem \ref{Thm:Abstract}.
\end{proof}

\section{Application: effectiveness of strong openness} \label{Sec:SOC}

Given a quasi-psh function $\varphi$, the \textit{multiplier ideal sheaf} $\calI(\varphi)$ is defined by
$$ \calI(\varphi)_x := \left\{ f_x\in\calO_x: |f|^2e^{-\varphi} \text{ is integrable near } x \right\}. $$
It is well-known that $\calI(\varphi)$ is a coherent analytic sheaf and $\calI(\varphi)_x=\calO_x$ whenever $\varphi(x)>-\infty$. In \cite[Remark 15.2.2]{DemaillyICTP}, Demailly posed the following ``strong openness conjecture (SOC)":
$$ \calI(\varphi) = \calI_+(\varphi) := \mathop{\cup}\limits_{\eps>0} \calI((1+\eps)\varphi). $$
Equivalently, if $f_x\in\calO_x$ and $|f|^2e^{-\varphi}$ is integrable near $x$, then $|f|^2e^{-(1+\eps)\varphi}$ is also integrable near $x$ for some $\eps>0$. When $\calI(\varphi)_x = \calO_x$, i.e., $e^{-\varphi}$ is integrable near $x$, this conjecture is also known as the ``openness conjecture (OC)".

OC and SOC in the one-dimensional case are well-known. In the two-dimensional case, OC and SOC were proved by Favre-Jonsson \cite{FJ} and Jonsson-Musta\c{t}\u{a} \cite{JM} respectively. Berndtsson \cite{BerndtssonSOC} proved the OC for any dimension by using the complex Brunn-Minkowski theory, and he also gave an effective estimate of $\eps$. Guan-Zhou proved the SOC in any dimension by movably using the $L^2$ extension theorem in \cite{GuanZhouSOC} and established an effectiveness result for SOC in \cite{GuanZhouEff}. Based on \cite{GuanZhouEff} and using the concavity of certain minimal $L^2$ integrals, Guan \cite{Guan2019} also obtained a sharp effectiveness result for SOC.

In \cite{Berndtsson2020}, Berndtsson proved the following \textit{global} version of the SOC by generalizing the arguments in \cite{BerndtssonSOC}.

\begin{theorem}[see \cite{Berndtsson2020}]
Let $X$ be a compact K\"ahler manifold and $(L,h)$ a Hermitian holomorphic line bundle over $X$. Assume that $\theta := \sqrt{-1}\Theta(L,h) \geq 0$ and $\phi$ is a quasi-psh function on $X$ such that $\theta + \kappa\ddbar\phi \geq 0$ for some constant $\kappa>1$. Given a holomorphic section $f\in\Gamma(X,K_X\otimes L)$ satisfying
$$ \int_X |f|_h^2e^{-\phi} < +\infty, $$
there exists a number $p>1$ such that
$$ \int_X |f|_h^2e^{-p\phi} < +\infty. $$
\end{theorem}

Since $X$ is compact, the above theorem is also a consequence of Guan-Zhou's solution of the SOC. In the following, we prove an \textit{effective} version of Berndtsson's result by using Theorem \ref{Thm:NewOptExt} and the ideas from \cite{GuanZhouEff} and \cite{Guan2019}.

\begin{theorem} \label{Thm:EffSOC}
Let $X$ be a weakly pseudoconvex K\"ahler manifold and $(L,h)$ a Hermitian holomorphic line bundle over $X$.
Assume that $\varphi$ and $\psi<0$ are two quasi-psh functions on $X$ such that
$$ \sqrt{-1}\Theta(L,h)+\ddbar(\varphi+\psi)\geq0 \quad\text{and}\quad \sqrt{-1}\Theta(L,h)+\ddbar(\varphi+\kappa\psi)\geq0, $$
for some constant $\kappa>1$.
Let $f\in\Gamma(X,K_X\otimes L)$ be a holomorphic section satisfying
$$ \int_X |f|_h^2 e^{-\varphi-\psi} < +\infty, $$
and $S$ be a compact subset of $X$. Define
$$ \alpha_0 := \sup\big\{ p\in(0,\kappa]: f_x \in \calI(\varphi+p\psi)_x \text{ for all } x\in S \big\}. $$
If $\alpha_0 < \kappa$ (otherwise, there is nothing to prove), then
$$ \alpha_0 - 1 \geq \frac{(\kappa-1) I_0}{\kappa (\int_X|f|_h^2e^{-\varphi-\psi} - \int_X|f|_h^2e^{-\varphi}) + I_0} > 0, $$
where
$$ I_0 := \inf\left\{ \int_X |g|_h^2e^{-\varphi}: g\in\Gamma(X,K_X\otimes L), g_x-f_x \in \mathop{\cup}\limits_{p>\alpha_0}\calI(\varphi+p\psi)_x, \forall x\in S \right\}. $$
\end{theorem}

\begin{proof}
Firstly, we need to show that $I_0$ is positive. We take a sequence $\{g_j\}_{j=1}^\infty$ in $\Gamma(X,K_X\otimes L)$ so that $I_0 = \lim_{j\to+\infty}\int_X|g_j|_h^2e^{-\varphi}$ and $(g_j-f)_x\in\cup_{p>\alpha_0}\calI(\varphi+p\psi)_x$ for all $x\in S$. Since $S$ is compact, by the strong Noetherian property of coherent analytic sheaves, there exists a constant $p_0>\alpha_0$ such that
$$ \mathop{\cup}\limits_{p>\alpha_0}\calI(\varphi+p\psi)|_S = \calI(\varphi+p_0\psi)|_S. $$
According to Montel's theorem, there exists a subsequence of $\{g_j\}_j$ that converges uniformly on any compact subset of $X$ to some $g\in\Gamma(X,K_X\otimes L)$. By Fatou's lemma, $\int_X|g|_h^2e^{-\varphi} \leq I_0$. By Cartan's closedness theorem for analytic submodules,
$$ (g-f)_x \in \calI(\varphi+p_0\psi)_x, \quad \forall x\in S. $$
In view of the definition of $\alpha_0$, we know $g\not\equiv0$, and then $I_0 \geq \int_X|g|_h^2e^{-\varphi} > 0$.

We fix a constant $p\in(\alpha_0,\kappa)$ for the moment.
We shall apply Theorem \ref{Thm:NewOptExt} to $(L,h)$, $\varphi$, $p\psi<0$ and $c(t)\equiv e^t$. Clearly, the curvature conditions are satisfied with $\delta=p/(\kappa-p)$. Therefore, for each $t<0$, there exists a holomorphic section $F_t\in\Gamma(X,K_X\otimes L)$ such that
$$ (F_t-f)|_{\{p\psi<t\}} \in \Gamma( \{p\psi<t\}, \calO(K_X\otimes L)\otimes \calI(\varphi+p\psi) ) $$
and
$$ \int_X |F_t|_h^2e^{-\varphi} \leq \frac{\kappa}{\kappa-p} e^{-t} \int_{\{p\psi<t\}} |f|_h^2e^{-\varphi}. $$
Since $\calI(\varphi+p\psi)_x=\calI(\varphi)_x$ whenever $\psi(x)>-\infty$, we know
$$ (F_t-f)_x \in \calI(\varphi+p\psi)_x, \quad \forall x\in S. $$
Consequently,
$$ \int_{\{p\psi<t\}} |f|_h^2e^{-\varphi} \geq \frac{\kappa-p}{\kappa} e^t \int_X|F_t|_h^2e^{-\varphi} \geq \frac{\kappa-p}{\kappa} e^t I_0. $$

By the Newton-Leibniz formula and the Fubini theorem,
\begin{align*}
	\int_X|f|_h^2e^{-\varphi-\psi} & = \int_X \left( 1+\int_\psi^0 e^{-t}dt \right) |f|_h^2e^{-\varphi} \\
	& = \int_X|f|_h^2e^{-\varphi} + \int_{-\infty}^0 e^{-t} \left( \int_{\{\psi<t\}}|f|_h^2e^{-\varphi} \right)dt.
\end{align*}
Therefore,
\begin{align*}
	\int_X|f|_h^2e^{-\varphi-\psi} & \geq \int_X|f|_h^2e^{-\varphi} + \int_{-\infty}^0 e^{-t} \left( \frac{(\kappa-p)}{\kappa} e^{pt} I_0 \right)dt \\
	& = \int_X|f|_h^2e^{-\varphi} + \frac{(\kappa-p)}{\kappa(p-1)} I_0.
\end{align*}
By elementary calculation, the above inequality yields
\begin{equation*}
	p-1 \geq \frac{(\kappa-1)I_0}{ \kappa(\int_X|f|_h^2e^{-\varphi-\psi} - \int_X|f|_h^2e^{-\varphi}) + I_0 }.
\end{equation*}
Letting $p\to\alpha_0^+$, we complete the proof.
\end{proof}

When $X$ is a compact K\"ahler manifold, we take $S=X$ and $\varphi\equiv0$, and then Theorem \ref{Thm:EffSOC} yields an effective version of Berndtsson's result. When $X$ is a pseudoconvex domain in $\CC^n$, $(L,h)$ is a trivial line bundle, $S$ is a single point, $\varphi\equiv0$ and $\psi$ is a psh function, by letting $\kappa\to+\infty$, Theorem \ref{Thm:EffSOC} recovers Guan's sharp effectiveness result for SOC.

\begin{theorem}[see \cite{Guan2019}]
Let $\Omega\ni x$ be a pseudoconvex domain in $\CC^n$ and $\psi<0$ be a psh function on $\Omega$. Assume that $f\in\calO(\Omega)$ and $\int_\Omega |f|^2e^{-\psi} d\lambda < +\infty$. If
$$ \alpha_0 := \sup\{ p\geq0: |f|^2e^{-p\psi} \text{ is integrable near } x \} $$
is finite, then
$$ \alpha_0-1 \geq \frac{I_0}{\int_\Omega|f|^2e^{-\psi}d\lambda - I_0} > 0, $$
where
$$ I_0 := \inf\left\{ \int_\Omega|g|^2d\lambda: g\in\calO(\Omega), g_x-f_x \in \calI_+(\alpha_0\psi)_x \right\}. $$
Equivalently, $f_x\in\calI(p\psi)_x$ whenever
$$ \frac{p}{p-1} > \frac{\int_\Omega|f|^2e^{-\psi}d\lambda}{I_0}. $$
\end{theorem}

\section{Some preparatory results} \label{Sec:Prep}

We collect some results that will be used in the proof of Theorem \ref{Thm:Existence}.

\begin{lemma} \label{Lemma:u-s-g}
Given a constant $\delta\geq0$ and a smooth gain $c(t)>0$ on $(-\infty,A)$, we assume that
\begin{itemize}
	\item[(i)] $A<+\infty$ and $c\in\calG_A$, or
	\item[(ii)] $c\in\calG_{A,T}$ and $\delta\leq\lim_{t\to A}\frac{c(t)}{-c'(t)}$.
\end{itemize}
Then
\begin{gather*}
u(t) := -\log\left( \delta c(A) + \int_t^Ac(\tau)d\tau \right), \\
s(t) := \frac{\delta^2 c(A) + \int_t^A \big( \delta c(A) + \int_{\tau_1}^A c(\tau_2)d\tau_2 \big) d\tau_1} {\delta c(A) + \int_t^Ac(\tau)d\tau}, \\
g(t) := \frac{\big( \delta c(A) + \int_t^Ac(\tau)d\tau \big)^2 - c(t) \big( \delta^2 c(A) + \int_t^A \big( \delta c(A) + \int_{\tau_1}^A c(\tau_2)d\tau_2 \big) d\tau_1 \big)} {c(t) \big( \delta c(A) + \int_t^Ac(\tau)d\tau \big)},
\end{gather*}
are smooth functions on $(-\infty,A)$ solving the ODEs
\begin{equation} \label{ODEs}
	\begin{cases} su'-s' \equiv 1, \\ su''-s''-s's'/g \equiv 0, \\ e^{-u}/(s+g) \equiv c. \end{cases}
\end{equation}
Moreover, the following inequalities hold:
$$ u'>0, \quad s'<0, \quad s>\delta, \quad g>0. $$
\end{lemma}

The ODE system \eqref{ODEs} plays a decisive role in Guan-Zhou's approach to the optimal $L^2$ extension problem (\cite{GuanZhou2015}), where they determined the twist factor and the weight function by solving \eqref{ODEs}. Notice that, when $A=+\infty$ and $c\in\calG_{A,T}$, we have $c(A)=0$ and the double integrals appearing in $s(t)$ and $g(t)$ are convergent.

\begin{proof}
The proof of the lemma is essentially contained in \cite{GuanZhou2015}. For the convenience of readers, we give the details. By direct computations, one can easily check that $u,s,g$ solve the ODEs, $u'>0$ and $s'=-gu'$. It remains to prove $s>\delta$ and $g>0$.

To prove $g>0$, we only need to show the positivity of
$$ J(t) := \frac{(\delta c(A) + \int_t^A c(\tau) d\tau)^2}{c(t)} - \left(\delta^2c(A) + \int_t^A \left( \delta c(A) + \int_{\tau_1}^A c(\tau_2) d\tau_2 \right) d\tau_1\right). $$
By direct computations,
$$ J'(t) = - \left(\delta c(A) + \int_t^A c(\tau) d\tau\right) - \frac{c'(t)(\delta c(A) + \int_t^A c(\tau) d\tau)^2}{c(t)^2}. $$
Therefore, $J'(t)<0$ whenever $c'(t)\geq0$.
We claim that $J'(t)<0$ for all $t<A$.

Case (i): if $c\in\calG_A$, then $c'(t)\geq0$ and $J'(t)<0$ for all $t<A$.

Case (ii): $c\in\calG_{A,T}$ and $\delta\leq\lim_{t\to A}\frac{c(t)}{-c'(t)}$. We may write
$$ J'(t) = \frac{c'(t) (\delta c(A) + \int_t^A c(\tau) d\tau)}{c(t)^2} K(t), $$
where
$$ K(t) := \frac{c(t)^2}{-c'(t)} - \left(\delta c(A) + \int_t^A c(\tau) d\tau\right). $$
By direct computations,
$$ K' = \frac{c}{(c')^2} \big(cc''-c'c'\big) = \frac{c^3}{(c')^2} (\log c)'' < 0 \quad \text{on } (T,A). $$
Since
$$ \lim_{t\to A} K(t) = c(A)\lim_{t\to A} \frac{c(t)}{-c'(t)} - \delta c(A) \geq 0, $$
it follows that $K(t)>0$ and $J'(t)<0$ on $(T,A)$. Moreover, for $t\leq T$, we have $c'(t)\geq0$ and $J'(t)<0$.

In both cases, we have $J'(t)<0$ for all $t<A$. Notice that, if $\delta c(A)\neq0$, then
$ \lim_{t\to A} J(t) = (\delta c(A))^2/c(A) - \delta^2c(A) = 0. $
If $\delta c(A)=0$, then
$$ \lim_{t\to A} J(t) = \lim_{t\to A} \frac{(\int_t^Ac(\tau)d\tau)^2}{c(t)} \geq 0. $$
Since $J'<0$, we conclude that $J(t)>0$ and $g(t)>0$ for all $t<A$.

Notice that, if $\delta c(A)\neq0$, then $\lim_{t\to A} s(t) = \delta^2c(A)/\delta c(A) = \delta$. If $\delta c(A)=0$, then $c(A)=0$ or $\delta=0$. If $c(A)=0$, then it follows from the l'Hospital rule that
\begin{equation*}
	\lim_{t\to A} s(t) = \lim_{t\to A} \frac{\int_t^A (\int_{\tau_1}^A c(\tau_2)d\tau_2) d\tau_1} {\int_t^Ac(\tau)d\tau} = \lim_{t\to A} \frac{\int_t^Ac(\tau)d\tau}{c(t)} = \lim_{t\to A} \frac{c(t)}{-c'(t)} \geq \delta.
\end{equation*}
If $\delta=0$, since $s>0$, we still have $\lim_{t\to A} s(t) \geq \delta$. Since $s'=-gu'<0$, we conclude that $s(t)>\delta$ for all $t<A$.
\end{proof}

\begin{theorem}[{see \cite[Theorem 6.1]{DemaillyAppro} and \cite[Lemma 3.9]{ZhouZhu2022}}] \label{Thm:ApproQPSH}
Let $\varphi$ and $\psi<A$ be two quasi-psh functions defined on a Hermitian manifold $(M,\omega)$. Assume that there exist a constant $\delta>0$ and two continuous real $(1,1)$-forms $\rho,\gamma$ on $M$ such that
$$ \ddbar(\varphi+\psi)\geq\rho \quad\text{and}\quad \ddbar(\varphi+(1+\delta^{-1})\psi)\geq\gamma. $$
Then for any relatively compact open set $D\Subset M$, there exist decreasing sequences of quasi-psh functions $\{\Phi_k\}_{k=1}^\infty$ and $\{\Psi_k\}_{k=1}^\infty$ on $D$ satisfying the following properties:

(1) $\Phi_k\searrow\varphi+\psi$ and $\Psi_k\searrow\varphi+(1+\delta^{-1})\psi$ on $D$ as $k\nearrow+\infty$.\par
(2) $\ddbar\Phi_k \geq \rho-\sigma_k\omega$ and $\ddbar\Psi_k \geq \gamma-\sigma_k\omega$, where $\sigma_k$ is a decreasing sequence of positive constants such that $\lim_{k\to+\infty}\sigma_k=0$.\par
(3) $\Phi_k$ and $\Psi_k$ are smooth on $D\setminus S_k$, where $S_k$ is an increasing sequence of analytic sets in $M$, with $S_k\subset \varphi^{-1}(-\infty)\cup\psi^{-1}(-\infty)$.\par
(4) If we define $\varphi_k := (1+\delta)\Phi_k-\delta\Psi_k$ and $\psi_k := \delta(\Psi_k-\Phi_k)$ on $D\setminus S_k$, then $\varphi\leq\varphi_k$ and $\psi\leq\psi_k<A$.
\end{theorem}

\newcommand{\exph}{\operatorname{exph}}
\begin{proof}
The proof is modified from \cite[Theorem 6.1]{DemaillyAppro}. Given a quasi-psh function $\phi$, we will denote by $\nu_x(\phi)$ the Lelong number of $\phi$ at $x$, and $E_c(\phi):=\{x:\nu_x(\phi)\geq c\}$ the upper-level set of Lelong numbers. By Siu's theorem, $E_c(\phi)$ are analytic sets. In \cite{DemaillyAppro}, Demailly defined the ``holomorphic" exponential map with respect to $\omega$,
$$ \exph:\mathcal{N}\subset T_M \to M, \quad (x,\xi)\mapsto\exph_x(\xi), $$
where $\mathcal{N}$ is an open neighborhood of the zero section of $T_M$ and $\xi\in T_{M,x}$.

Let $n:=\dim M$. We select a smooth cutoff function $\chi:\RR\to\RR$ such that
$$ \chi(t)>0\text{ for }t<1, \quad \chi(t)=0\text{ for }t\geq1, \quad \int_{\CC^n}\chi(|v|^2)d\lambda(v)=1. $$
Since $D\Subset M$ is relatively compact, there exists a constant $\eps'_0>0$ such that
$$ \widetilde{\varphi}(x,w) := \int_{T_{M,x}} \varphi\big(\exph_x(w\xi)\big) \chi(|\xi|^2) d\lambda(\xi) $$
and
$$ \widetilde{\psi}(x,w) := \int_{T_{M,x}} \psi\big(\exph_x(w\xi)\big) \chi(|\xi|^2) d\lambda(\xi) $$
are smooth functions on $\overline{D}\times\{w\in\CC:0<|w|<\eps'_0\}$. Here $d\lambda$ denotes the Lebesgue measure on $\CC^n$ or $(T_{M,x},\omega_x)$.

In the following, we fix a smooth semi-positive $(1,1)$-form $\varpi$ on $M$ such that
$$ \big(\sqrt{-1}\Theta(T_M,\omega)+2\varpi\otimes\Id_{T_M}\big)(\theta\otimes\xi,\theta\otimes\xi)\geq0, \quad \forall \theta,\xi\in T_M \text{ with } \inner{\theta,\xi}=0. $$
We define
\begin{gather*}\begin{cases}
\widetilde{\Phi}(x,w) := \widetilde{\varphi}(x,w) + \widetilde{\psi}(x,w) + |w| \\
\widetilde{\Psi}(x,w) := \widetilde{\varphi}(x,w) + (1+\delta^{-1}) \widetilde{\psi}(x,w) + (1+(2\delta)^{-1})|w|
\end{cases}\end{gather*}
on $\overline{D}\times\{0<|w|<\eps'_0\}$. Applying the same arguments as in \cite[Remark 4.7]{DemaillyAppro} to $\varphi+\psi$ and $\varphi+(1+\delta^{-1})\psi$, we see that there exist a constant $\eps_0\in(0,\eps'_0)$ and a continuous increasing function $\sigma(t)$ with $\lim_{t\to0}\sigma(t)=0$ such that
\begin{gather*}
	\ddbar\widetilde{\Phi}_{(x,w)} [\theta,\eta]^2 \geq \rho_x[\theta]^2 - \alpha(x,|w|)\varpi_x[\theta]^2 - \sigma(|w|)|\theta|^2, \\
	\ddbar\widetilde{\Psi}_{(x,w)} [\theta,\eta]^2 \geq \gamma_x[\theta]^2 - \beta(x,|w|)\varpi_x[\theta]^2 - \sigma(|w|)|\theta|^2,
\end{gather*}
on $\overline{D}\times\{0<|w|<\eps_0\}$, where
$$ \alpha(x,t) := t\frac{\pd}{\pd t}\big(\widetilde{\Phi}(x,t)\big) \quad\text{and}\quad \beta(x,t) := t\frac{\pd}{\pd t}\big(\widetilde{\Psi}(x,t)\big) $$
are \textit{non-negative} continuous functions which are increasing in $t$. Moreover,
$$ \lim_{t\to0}\alpha(x,t)=\nu_x(\varphi+\psi) \quad\text{and}\quad \lim_{t\to0}\beta(x,t)=\nu_x(\varphi+(1+\delta^{-1})\psi). $$
Since $\varphi$ and $\psi$ are quasi-psh, by taking a smaller $\eps_0$, we may also assume that
$$  t\frac{\pd}{\pd t}\big(\widetilde{\varphi}(x,t)+\tfrac{t}{2}\big) \geq 0 \quad\text{and}\quad t\frac{\pd}{\pd t}\big(\widetilde{\psi}(x,t)+\tfrac{t}{2}\big) \geq 0 $$
on $\overline{D}\times(0,\eps_0)$. Notice that Demailly's \cite{DemaillyAppro} results are stated for \textit{compact} manifolds, but we still have a uniform estimate on a relatively compact open subset when $M$ is non-compact.

Following Kiselman's idea, we consider the Legendre transforms
\begin{gather*}
\Phi_{c,\eps}(x) := \inf_{0<|w|<1} \left( \widetilde{\Phi}(x,\eps w) +\frac{\eps}{1-|w|^2} - c\log|w| \right), \\
\Psi_{c,\eps}(x) := \inf_{0<|w|<1} \left( \widetilde{\Psi}(x,\eps w) +\frac{\eps}{1-|w|^2} - c\log|w| \right),
\end{gather*}
where $c\in(0,+\infty)$ and $\eps\in(0,\eps_0)$. Clearly, $\Phi_{c,\eps}(x)$ and $\Psi_{c,\eps}(x)$ are increasing with respect to $c$ and $\eps$. Moreover,
\begin{gather*}
\lim_{\eps\to0}\Phi_{c,\eps}(x) = \lim_{w\to0}\widetilde{\Phi}(x,w) = \varphi(x)+\psi(x), \\
\lim_{\eps\to0}\Psi_{c,\eps}(x) = \lim_{w\to0}\widetilde{\Psi}(x,w) = \varphi(x)+(1+\delta^{-1})\psi(x).
\end{gather*}
By the same proof as in \cite[Theorem 6.1]{DemaillyAppro}, we can show that
\begin{gather*}
\Phi_{c,\eps}\in C^\infty(D\setminus E_c(\varphi+\psi)), \quad \Psi_{c,\eps}\in C^\infty(D\setminus E_c(\varphi+(1+\delta^{-1})\psi)), \\
\ddbar\Phi_{c,\eps} \geq \rho-c\varpi-\sigma(\eps)\omega, \quad \ddbar\Psi_{c,\eps} \geq \gamma-c\varpi-\sigma(\eps)\omega.
\end{gather*}
We define
\begin{gather*}
\varphi_{c,\eps} := (1+\delta)\Phi_{c,\eps} - \delta\Psi_{c,\eps} \quad\text{and}\quad \psi_{c,\eps} := \delta (\Psi_{c,\eps}-\Phi_{c,\eps})
\end{gather*}
on $D\setminus\Sigma_c$, where $\Sigma_c := E_c(\varphi+\psi)\cup E_c(\varphi+(1+\delta^{-1})\psi)$ is an analytic set in $M$. Clearly, $\Sigma_c\subset\varphi^{-1}(-\infty)\cup\psi^{-1}(-\infty)$.

In the following, we estimate $\varphi_{c,\eps}$ and $\psi_{c,\eps}$ by using Zhou-Zhu's idea \cite{ZhouZhu2022}. Since
$$ \inf_w(f(w)+g(w)) - \inf_w f(w) \geq \inf_w g(w), $$
we know
$$ \varphi_{c,\eps}(x) \geq \inf_{0<|w|<1} \left( \widetilde{\varphi}(x,\eps w) + \frac{1}{2}|\eps w| + \frac{\eps}{1-|w|^2} - c\log|w| \right). $$
Recall that $\frac{\pd}{\pd t}\big(\widetilde{\varphi}(x,t)+\tfrac{t}{2}\big) \geq 0$.
Since the right hand side is increasing in $\eps$ and converges to $\varphi(x)$ as $\eps\to0$, we know $\varphi_{c,\eps}(x)\geq\varphi(x)$. Similarly, we have
$$ \psi_{c,\eps}(x) \geq \inf_{0<|w|<1} \left( \widetilde{\psi}(x,\eps w) + \frac{1}{2}|\eps w| \right), $$
and then $\psi_{c,\eps}(x)\geq\psi(x)$. Moreover, since
$$ \inf_w(f(w)+g(w)) - \inf_w f(w) \leq \sup_w g(w), $$
it is clear that
$$ \psi_{c,\eps}(x) \leq \sup_{0<|w|<1} \left( \widetilde{\psi}(x,\eps w) + \frac{1}{2}|\eps w| \right) \leq \sup_U\psi+\frac{\eps}{2}, $$
where $U:=\{\exph_x(\xi):x\in D,|\xi|<\eps_0\}$. As $\exph$ is smooth and $D\Subset M$, we know $U\Subset M$, and then $\sup_U\psi<A$. Consequently, $\psi_{c,\eps}<A$ for all $\eps\ll1$.

Finally, we choose a sequence $\{\eps_k\}_{k=1}^\infty$ decreasing to $0$ and set
$$ \Phi_k = \Phi_{\eps_k,\eps_k} \quad\text{and}\quad \Psi_k = \Psi_{\eps_k,\eps_k}. $$
Since there exists some constant $C>0$ such that $C\omega\geq\varpi$ on $D\Subset M$, it is clear that $\{\Phi_k\}_{k=1}^\infty$ and $\{\Psi_k\}_{k=1}^\infty$ satisfy all the requirements.
\end{proof}

\begin{theorem}[{see \cite[Remark 12.5]{DemaillyICTP}}] \label{Thm:L2ExistenceErrTerm}
Let $M$ be a complete K\"ahler manifold of dimension $n$, equipped with a not necessarily complete K\"ahler metric $\omega$, and let $(E,h)$ be a Hermitian vector bundle over $M$. Let $\eta>0$ and $\lambda>0$ be bounded smooth functions on $M$. Define
\begin{equation*}
	\Theta := \eta\sqrt{-1}\Theta(E,h) -\ddbar\eta \otimes\Id_E -\lambda^{-1}\dwdbar{\eta} \otimes\Id_E.
\end{equation*}
Assume there is a constant $\delta\geqslant0$ such that $\Theta+\delta\omega\otimes\Id_E$ is Nakano semi-positive. Given a $\bar{\pd}$-closed differential form $g\in L_{n,q}^2(M,E;\omega,h)$ $(1\leqslant q\leqslant n)$, if
\begin{equation*}
	\int_M\inner{[\Theta+\delta\omega\otimes\Id_E,\Lambda_\omega]^{-1}g,g}_{\omega,h}dV_\omega<+\infty,
\end{equation*}
then there exist an approximate solution $f\in L_{n,q-1}^2(M,E;\omega,h)$ and a correcting term $w\in L_{n,q}^2(M,E;\omega,h)$ so that $\bar{\pd}f+\sqrt{\delta q}\,w=g$ and
\begin{align*}
	&\, \int_M \frac{1}{\eta+\lambda}|f|_{\omega,h}^2dV_\omega + \int_M|w|_{\omega,h}^2dV_\omega \\
	\leqslant &\, \int_M\inner{[\Theta+\delta\omega\otimes\Id_E,\Lambda_\omega]^{-1}g,g}_{\omega,h}dV_\omega.
\end{align*}
\end{theorem}

\begin{theorem}[{see \cite[Th\'eor\`eme 1.3 and 1.5]{Demailly1982}}] \label{Thm:CompleteKahler}
(1) Every weakly pseudoconvex K\"ahler manifold admits a complete K\"ahler metric.	(2) Let $M$ be a K\"ahler manifold and $S$ be an analytic subset of $M$. If $D\Subset M$ admits a complete K\"ahler metric, then $D\setminus S$ also supports a complete K\"ahler metric.
\end{theorem}

\begin{lemma}[{see \cite[Lemme 6.9]{Demailly1982}}] \label{Lemma:dbarOverS}
Let $D\subset\CC^n$ be an open set and $S$ be an analytic subset of $D$. Assume that $f$ is a $(p,q-1)$-form on $D$ with $L_\loc^2$ coefficients and $g$ is a $(p,q)$-form on $D$ with $L_\loc^1$ coefficients. If $\bar{\pd}f=g$ on $D\setminus S$ in the sense of distributions, then $\bar{\pd}f=g$ on $D$ in the sense of distributions.
\end{lemma}

\begin{lemma}[{see \cite{XuZhouMA}}] \label{Lemma:WeakLim}
Let $E$ be a holomorphic vector bundle over a complex manifold $M$. Let $h,\widetilde{h}$ be Hermitian metrics on $E$, let $\omega,\widetilde{\omega}$ be Hermitian metrics on $M$, and let $dV,\widetilde{dV}$ be continuous volume forms on $M$. Denote
\begin{equation*}
	\calH := L_{p,q}^2(M,E;\omega,h,dV) \quad\text{and}\quad
	\widetilde{\calH} := L_{p,q}^2(M,E;\widetilde{\omega},\widetilde{h},\widetilde{dV}).
\end{equation*}

(1) Let $\{f^k\}_{k=1}^\infty$ be a sequence in $\calH$ that converges weakly to some $f$, and $\{\eta^k\}_{k=1}^\infty$ be a sequence of measurable functions on $M$ that converges pointwise to some $\eta$. Assume that $\sup_k\sup_M|\eta^k|<+\infty$. Then $\eta^k f^k \rightharpoonup \eta f$ in $\calH$.

(2) Let $\{f^k\}_{k=1}^\infty$ be a sequence in $\calH\cap\widetilde{\calH}$. Assume that $f^k\rightharpoonup f$ in $\calH$ and $\sup_k\|f^k\|_{\widetilde{\calH}}<+\infty$. Then $f\in\calH\cap\widetilde{\calH}$ and $f^k\rightharpoonup f$ in $\widetilde{\calH}$.
\end{lemma}

\section{The proof of Theorem \ref{Thm:Existence}} \label{Sec:Existence}

We divide the proof of Theorem \ref{Thm:Existence} into six steps. In Steps 1 to 5, we assume that $c(t)$ is \textit{smooth}. We consider non-smooth $c\in\calG_A$ in Step 6. Since $a,b$ are fixed constants, we write $v=v_{a,b}$ and $\chi=\chi_{a,b}$ for simplicity.

\textit{\bfseries Step 1: approximate $v$, $\chi$, $\varphi$ and $\psi$ by smooth functions.}

Let $\theta\in C_c^\infty(\RR)$ be a smooth function so that $\supp\theta\subset(-1,1)$, $\theta\geq 0$, $\theta(t)=\theta(-t)$ and $\int_\RR\theta(t)dt=1$. For any $\eps>0$, we define $\theta_\eps(t)=\frac{1}{\eps}\theta(\frac{t}{\eps})$. Then we construct a family $\{v_\eps\}_{\eps\in(0,b/8)}$ of smooth approximations for $v$:
\begin{equation*}
	v_\eps(t) = \int_{-\infty}^t \left( \int_{-\infty}^{\tau_1} \frac{1}{b-4\eps} \one_{(a-b+2\eps,a-2\eps)}*\theta_\eps d\tau_2 \right) d\tau_1 + \left(a-\frac{b}{2}\right).
\end{equation*}
We set $\chi_\eps(t)=1-v_\eps'(t)$. It is easy to check that:
\begin{itemize}
	\item $0\leq\chi_\eps(t)\leq1$ and $v_\eps(t)\geq t$ for all $t\in\RR$;
	\item $\chi_\eps(t)\equiv1$ and $v_\eps(t)\equiv a-b/2$ for $t\leq a-b+\eps$;
	\item $\chi_\eps(t)\equiv0$ and $v_\eps(t)\equiv t$ for $t\geq a-\eps$;
	\item $v_\eps(t)$ and $\chi_\eps(t)$ converge pointwise to $v(t)$ and $\chi(t)$ as $\eps\rightarrow0$.
\end{itemize}
We define $u(t),s(t)$ and $g(t)$ as in Lemma \ref{Lemma:u-s-g}. They are smooth functions on $(-\infty,A)$ satisfying the following conditions:
\begin{gather*}
	u'>0, \quad s'<0, \quad s>\delta, \quad g>0, \\
	su'-s'\equiv 1, \quad su''-s''-s's'/g\equiv 0, \quad e^{-u}/(s+g)\equiv c.
\end{gather*}

Since $\Omega$ is weakly pseudoconvex, there exists a sequence $\{D^k\}_{k=1}^\infty$ of domains in $\Omega$ such that $D^k\Subset D^{k+1}\Subset \Omega$, $\cup_kD^k=\Omega$ and each $D^k$ is also weakly pseudoconvex. In particular, each $D^k$ admits a complete K\"ahler metric.
Since $\psi<A$ is upper semi-continuous, there are constants $A_k\in(a,A)$ such that $\psi<A_k$ on $D^{k+2}\Subset\Omega$. Similarly, $\varphi<B_k$ on $D^{k+2}\Subset\Omega$ for some constants $B_k\in\RR$.

{\itshape Let $n:=\dim\Omega$. Let $k\in\NN_+$ and $\eps\in(0,b/8)$ be fixed until Step 5.}

According to Theorem \ref{Thm:ApproQPSH}, there are two decreasing sequences of quasi-psh functions $\{\Phi_{k,\nu}\}_{\nu=1}^\infty$ and $\{\Psi_{k,\nu}\}_{\nu=1}^\infty$ on $D^{k+1}\Subset\Omega$ satisfying the following conditions:
\begin{itemize}
\item $\Phi_{k,\nu}\searrow\varphi+\psi$ and $\Psi_{k,\nu}\searrow\varphi+(1+\delta^{-1})\psi$ on $D^{k+1}$ as $\nu\nearrow+\infty$;
\item $\ddbar\Phi_{k,\nu} \geq \gamma_1-\sigma_{k,\nu}\omega$ and $\ddbar\Psi_{k,\nu} \geq \gamma_2-\sigma_{k,\nu}\omega$, where $\sigma_{k,\nu}$ are positive constants such that $\lim_{\nu\rightarrow+\infty} \sigma_{k,\nu}=0$;
\item $\Phi_{k,\nu}$ and $\Psi_{k,\nu}$ are smooth on $D^{k+1}\setminus S_{k,\nu}$, where $S_{k,\nu}$ are analytic sets in $D^{k+2}$, and $S_{k,\nu}\subset S:=\varphi^{-1}(-\infty)\cup\psi^{-1}(-\infty)$;
\item Define $\varphi_{k,\nu}:=(1+\delta)\Phi_{k,\nu}-\delta\Psi_{k,\nu}$ and $\psi_{k,\nu}:=\delta(\Psi_{k,\nu}-\Phi_{k,\nu})$ on $D^{k+1}\setminus S_{k,\nu}$, then $\varphi\leq\varphi_{k,\nu}$ and $\psi\leq\psi_{k,\nu}<A_k$.
\end{itemize}
Since $\Phi_{k,\nu}\searrow\varphi+\psi$ and $\varphi+\psi<A_k+B_k$ on $D^{k+1}$, there exists an integer $\nu_0\geq1$ such that $\Phi_{k,\nu_0}<A_k+B_k$ on $D^k\Subset D^{k+1}$. Without loss of generality, we may assume that $\Phi_{k,\nu}\leq A_k+B_k$ on $D^k$ for all $\nu\geq1$.

\textit{\bfseries Step 2: estimate the curvature of the twisted metric.}

Clearly, $v_\eps(\psi_{k,\nu})\in C^\infty(D^k\setminus S_{k,\nu})$. Since $v_\eps(t)$ is increasing and $A_k>a$, it is clear that $a-b/2\leq v_\eps(\psi_{k,\nu})\leq A_k<A$ on $D^k\setminus S_{k,\nu}$. Therefore,
\begin{equation*}
\begin{cases}
	\phi_{\eps,k,\nu} = u(v_\eps(\psi_{k,\nu})) \\
	\eta_{\eps,k,\nu} = s(v_\eps(\psi_{k,\nu})) \\
	\lambda_{\eps,k,\nu} = g(v_\eps(\psi_{k,\nu}))
\end{cases}
\end{equation*}
are bounded smooth functions on $D^k\setminus S_{k,\nu}$. We consider the following smooth Hermitian metric on $E|_{D^k\setminus S_{k,\nu}}$:
$$ h_{\eps,k,\nu} := he^{-\varphi_{k,\nu}-\psi_{k,\nu}-\phi_{\eps,k,\nu}}. $$
For simplicity, we denote by $|\cdot|_{\eps,k,\nu}$ and $\inner{\cdot,\cdot}_{\eps,k,\nu}$ the fibre metric and the inner product on $\wedge^{p,q}T^*\Omega\otimes E$ induced by $\omega$ and $h_{\eps,k,\nu}$.

In view of Theorem \ref{Thm:L2ExistenceErrTerm}, we define
\begin{align*}
	\Theta_{\eps,k,\nu} := \eta_{\eps,k,\nu}\sqrt{-1}\Theta(E,h_{\eps,k,\nu}) - \ddbar\eta_{\eps,k,\nu}\otimes\Id_E \\
	- \lambda_{\eps,k,\nu}^{-1}\dwdbar{\eta_{\eps,k,\nu}}\otimes\Id_E
\end{align*}
on $D^k\setminus S_{k,\nu}$. For simplicity, we will omit $\cdot\otimes\Id_E$. By direct computations,
\begin{align*}
	\Theta_{\eps,k,\nu} = &\, s(v_\eps(\psi_{k,\nu})) \sqrt{-1}\Theta(E,he^{-\varphi_{k,\nu}-\psi_{k,\nu}}) \\
	& + (su'-s')|_{v_\eps(\psi_{k,\nu})} \ddbar (v_\eps(\psi_{k,\nu})) \\
	& + (su''-s''-g^{-1}s's')|_{v_\eps(\psi_{k,\nu})} \dwdbar{(v_\eps(\psi_{k,\nu}))}.
\end{align*}
Since $su'-s' \equiv 1$ and $su''-s''-g^{-1}s's' \equiv 0$, it follows that
\begin{align*}
	\Theta_{\eps,k,\nu} = &\, s(v_\eps(\psi_{k,\nu})) \sqrt{-1}\Theta(E,he^{-\varphi_{k,\nu}-\psi_{k,\nu}}) + \ddbar (v_\eps(\psi_{k,\nu})) \\
	= &\, s(v_\eps(\psi_{k,\nu})) \big( \sqrt{-1}\Theta(E,h) + \ddbar{\varphi_{k,\nu}} + \ddbar{\psi_{k,\nu}} \big) \\
	& + v_\eps'(\psi_{k,\nu})\ddbar{\psi_{k,\nu}} + v_\eps''(\psi_{k,\nu})\dwdbar{\psi_{k,\nu}}.
\end{align*}
By the construction of $\varphi_{k,\nu}$ and $\psi_{k,\nu}$, we can rewrite the equation as
\begin{align*}
	\Theta_{\eps,k,\nu} = &\, (s(v_\eps(\psi_{k,\nu}))-\delta v_\eps'(\psi_{k,\nu})) (\sqrt{-1}\Theta(E,h) + \ddbar{\Phi_{k,\nu}}) \\
	& + \delta v_\eps'(\psi_{k,\nu}) (\sqrt{-1}\Theta(E,h) + \ddbar{\Psi_{k,\nu}}) \\
	& + v_\eps''(\psi_{k,\nu})\dwdbar{\psi_{k,\nu}}.
\end{align*}
Since $s>\delta$ and $0\leq v_\eps'\leq1$, the curvature assumptions of the theorem imply
\begin{align*}
	\Theta_{\eps,k,\nu} \geq_\Nak &\, (s(v_\eps(\psi_{k,\nu}))-\delta v_\eps'(\psi_{k,\nu})) (\sqrt{-1}\Theta(E,h)+\gamma_1-\sigma_{k,\nu}\omega) \\
	& + \delta v_\eps'(\psi_{k,\nu}) (\sqrt{-1}\Theta(E,h)+\gamma_2-\sigma_{k,\nu}\omega) \\
	& + v_\eps''(\psi_{k,\nu})\dwdbar{\psi_{k,\nu}} \\
	\geq_\Nak &\, - s(v_\eps(\psi_{k,\nu}))\sigma_{k,\nu}\omega + v_\eps''(\psi_{k,\nu})\dwdbar{\psi_{k,\nu}}.
\end{align*}
Since $s>\delta$, $s'<0$ and $v_\eps\geq a-b/2$, it is clear that $\delta<s(v_\eps(\psi_{k,\nu}))\leq s(a-b/2)$. With $C:=s(a-b/2)$, we conclude that
\begin{equation} \label{Eq:LowBdCurv}
	\Theta_{\eps,k,\nu} + \sigma_{k,\nu} C \omega \geq_\Nak v_\eps''(\psi_{k,\nu})\dwdbar{\psi_{k,\nu}} \geq_\Nak 0.
\end{equation}

\textit{\bfseries Step 3: solving $\bar{\pd}$-equations with error terms.}

Recall that, $S_{k,\nu}$ is an analytic set in $D^{k+2}$ and $D^k\Subset D^{k+2}$ admits a complete K\"ahler metric. Then it follows from Theorem \ref{Thm:CompleteKahler} that $D^k\setminus S_{k,\nu}$ also admits a complete K\"ahler metric.

Since $\psi_{k,\nu}\geq\psi$, we see that $\chi_\eps(\psi_{k,\nu})$ is supported in $\{\psi_{k,\nu}\leq a-\eps\} \subset \Omega_a$, and then $\chi_\eps(\psi_{k,\nu})f$ is a smooth $(n,0)$-form on $D^k\setminus S_{k,\nu}$. We define
$$ \xi_{\eps,k,\nu} := \bar{\pd}(\chi_\eps(\psi_{k,\nu})f) = - v_\eps''(\psi_{k,\nu}) \cdot \bar{\pd}\psi_{k,\nu}\wedge f. $$
For any $x\in D^k\setminus S_{k,\nu}$ and $\alpha\in(\wedge^{n,1}T^*\Omega\otimes E)_x$, direct computations show that
\begin{align*}
	|\inner{\alpha,\xi_{\eps,k,\nu}}_{\eps,k,\nu}|^2 & = v_\eps''(\psi_{k,\nu})^2 \cdot |\inner{\alpha,\bar{\pd}\psi_{k,\nu}\wedge f}_{\eps,k,\nu}|^2 \\
	& \leq v_\eps''(\psi_{k,\nu})^2 \cdot |f|_{\eps,k,\nu}^2 \inner{[\dwdbar{\psi_{k,\nu}},\Lambda_\omega]\alpha,\alpha}_{\eps,k,\nu} \\
	& = v_\eps''(\psi_{k,\nu})|f|_{\eps,k,\nu}^2 \cdot \inner{[v''_\eps(\psi_{k,\nu})\dwdbar{\psi_{k,\nu}},\Lambda_\omega]\alpha,\alpha}_{\eps,k,\nu} \\
	& \leq v_\eps''(\psi_{k,\nu})|f|_{\eps,k,\nu}^2 \cdot \inner{[\Theta_{\eps,k,\nu}+\sigma_{k,\nu} C\omega,\Lambda_\omega]\alpha,\alpha}_{\eps,k,\nu}.
\end{align*}
Let $B_{\eps,k,\nu} := [\Theta_{\eps,k,\nu}+\sigma_{k,\nu} C\omega,\Lambda_\omega]$. Then the above inequality implies
\begin{align*}
	\inner{B_{\eps,k,\nu}^{-1}\xi_{\eps,k,\nu}, \xi_{\eps,k,\nu}}_{\eps,k,\nu} & \leq v_\eps''(\psi_{k,\nu}) |f|_{\eps,k,\nu}^2 \\
	& = v_\eps''(\psi_{k,\nu}) |f|_{\omega,h}^2 e^{-\varphi_{k,\nu}-\psi_{k,\nu}-u(v_\eps(\psi_{k,\nu}))}.
\end{align*}

Recall that, $u'>0$, $v_\eps\geq a-b/2$ and $v_\eps''\leq1/(b-4\eps)<2/b$. Since $\varphi_{k,\nu}\geq\varphi$ and $\psi_{k,\nu}\geq\psi$ on $D^k\setminus S_{k,\nu}$, we have
\begin{align*}
	&\, \int_{D^k\setminus S_{k,\nu}} \inner{B_{\eps,k,\nu}^{-1} \xi_{\eps,k,\nu},\xi_{\eps,k,\nu}}_{\eps,k,\nu} dV_\omega \\
	\leq &\, \int_{D^k\setminus S_{k,\nu}} v_\eps''(\psi_{k,\nu}) |f|_{\omega,h}^2 e^{-\varphi_{k,\nu}-\psi_{k,\nu}-u(v_\eps(\psi_{k,\nu}))} dV_\omega \\
	\leq &\, \frac{2}{b}e^{-u(a-b/2)} \int_{D^k\setminus S_{k,\nu}} \one_{\{a-b+\eps<\psi_{k,\nu}<a-\eps\}} |f|_{\omega,h}^2e^{-\varphi_{k,\nu}-\psi_{k,\nu}} dV_\omega \\
	\leq &\, \frac{2}{b}e^{-u(a-b/2)} e^{-a+b} \int_{D^k\cap\Omega_a} |f|_{\omega,h}^2e^{-\varphi} dV_\omega =: Q_k < +\infty.
\end{align*}
Recall that, $\lim_{\nu\to+\infty} \varphi_{k,\nu}=\varphi$ and $\lim_{\nu\to+\infty} \psi_{k,\nu}=\psi$ on $D^k\setminus S$, where $S\supset S_{k,\nu}$ is a set of zero measure. By Lebesgue's dominated convergence theorem,
\begin{equation}\label{Eq:LimRHS}
\begin{aligned}
	\lim_{\nu\rightarrow+\infty} \int_{D^k\setminus S_{k,\nu}} v_\eps''(\psi_{k,\nu}) |f|_{\omega,h}^2 e^{-\varphi_{k,\nu}-\psi_{k,\nu}-u(v_\eps(\psi_{k,\nu}))} dV_\omega & \\
	= \int_{D^k} v_\eps''(\psi) |f|_{\omega,h}^2 e^{-\varphi-\psi-u(v_\eps(\psi))} dV_\omega & \leq Q_k.
\end{aligned}
\end{equation}

Recall that, $\eta_{\eps,k,\nu}>0$ and $\lambda_{\eps,k,\nu}>0$ are bounded smooth functions on $D^k\setminus S_{k,\nu}$. According to Theorem \ref{Thm:L2ExistenceErrTerm} and the inequality \eqref{Eq:LowBdCurv}, there exist differential forms
\begin{equation*}
	\gamma_{\eps,k,\nu}\in L_{n,0}^2(D^k\setminus S_{k,\nu},E;\omega,h_{\eps,k,\nu}) \quad\text{and}\quad w_{\eps,k,\nu}\in L_{n,1}^2(D^k\setminus S_{k,\nu},E;\omega,h_{\eps,k,\nu})
\end{equation*}
such that
\begin{equation} \label{Eq:SolErrTerm}
	\bar{\pd}\gamma_{\eps,k,\nu} + \sqrt{\sigma_{k,\nu} C}\,w_{\eps,k,\nu} = \xi_{\eps,k,\nu} = \bar{\pd}\left(\chi_\eps(\psi_{k,\nu})f\right)
\end{equation}
on $D^k\setminus S_{k,\nu}$ in the sense of distribution and
\begin{align*}
	\int_{D^k\setminus S_{k,\nu}} \frac{|\gamma_{\eps,k,\nu}|_{\eps,k,\nu}^2}{\eta_{\eps,k,\nu}+\lambda_{\eps,k,\nu}} dV_\omega
	& + \int_{D^k\setminus S_{k,\nu}}|w_{\eps,k,\nu}|_{\eps,k,\nu}^2dV_\omega \\
	& \leq \int_{D^k\setminus S_{k,\nu}} \inner{B_{\eps,k,\nu}^{-1}\xi_{\eps,k,\nu},\xi_{\eps,k,\nu}}_{\eps,k,\nu} dV_\omega.
\end{align*}
By the definitions of $\phi_{\eps,k,\nu}, \eta_{\eps,k,\nu}, \lambda_{\eps,k,\nu}$ and $h_{\eps,k,\nu}$, the above inequality implies
\begin{equation}\label{Eq:EstSol}
\begin{aligned}
	&\, \int_{D^k\setminus S_{k,\nu}} |\gamma_{\eps,k,\nu}|_{\omega,h}^2 e^{-\varphi_{k,\nu}-\psi_{k,\nu}} c(v_\eps(\psi_{k,\nu})) dV_\omega \\
	&\, + \int_{D^k\setminus S_{k,\nu}} |w_{\eps,k,\nu}|_{\omega,h}^2 e^{-\varphi_{k,\nu}-\psi_{k,\nu}-u(v_\eps(\psi_{k,\nu}))} dV_\omega \\
	\leq &\, \int_{D^k\setminus S_{k,\nu}} v_\eps''(\psi_{k,\nu}) e^{-\varphi_{k,\nu}-\psi_{k,\nu}-u(v_\eps(\psi_{k,\nu}))} |f|_{\omega,h}^2 dV_\omega \leq Q_k.
\end{aligned}
\end{equation}

\textit{\bfseries Step 4: let $\nu\to+\infty$.}

Since $\varphi_{k,\nu}+\psi_{k,\nu}<A_k+B_k$ and $a-b/2 \leq v_\eps(\psi_{k,\nu}) \leq A_k$ on $D^k\setminus S_{k,\nu}$, and $u'>0$, it follows from the inequality \eqref{Eq:EstSol} that
\begin{gather*}
	\int_{D^k\setminus S_{k,\nu}}|\gamma_{\eps,k,\nu}|_{\omega,h}^2dV_\omega \leq \frac{\exp(A_k+B_k)}{\min_{[a-b/2,A_k]} c} Q_k < +\infty, \\
	\int_{D^k\setminus S_{k,\nu}}|w_{\eps,k,\nu}|_{\omega,h}^2dV_\omega \leq \exp\big( A_k+B_k+u(A_k) \big) Q_k < +\infty.
\end{gather*}
Because $S_{k,\nu}$ is a set of zero measure, $\gamma_{\eps,k,\nu}$ (resp. $w_{\eps,k,\nu}$) can be regarded as an element of $L_{n,0}^2(D^k,E;\omega,h)$ (resp. $L_{n,1}^2(D^k,E;\omega,h)$). Similarly, since
\begin{equation*}
	\int_{D^k\setminus S_{k,\nu}} |\chi_\eps(\psi_{k,\nu})f|_{\omega,h}^2 dV_\omega \leq \exp(B_k) \int_{D^k\cap\Omega_a} |f|_{\omega,h}^2e^{-\varphi} dV_\omega< +\infty,
\end{equation*}
$\chi_\eps(\psi_{k,\nu})f$ can also be regarded as an element of $L_{n,0}^2(D^k,E;\omega,h)$. By Lemma \ref{Lemma:dbarOverS} and the equation \eqref{Eq:SolErrTerm},
$$ \bar{\pd}\big( \chi_\eps(\psi_{k,\nu})f - \gamma_{\eps,k,\nu} \big) = \sqrt{\sigma_{k,\nu} C}\,w_{\eps,k,\nu} $$
on $D^k$ in the sense of distribution.

Since $\{\gamma_{\eps,k,\nu}\}_\nu$ is a bounded sequence in $L_{n,0}^2(D^k,E;\omega,h)$, by passing to a subsequence, we may simply assume that $\gamma_{\eps,k,\nu}$ converges weakly to some $\gamma_{\eps,k} \in L_{n,0}^2(D^k,E;\omega,h)$.
Since $\{w_{\eps,k,\nu}\}_\nu$ is a bounded sequence in $L_{n,1}^2(D^k,E;\omega,h)$ and $\lim_{\nu\rightarrow+\infty}\sigma_{k,\nu}=0$, it is clear that $\sqrt{\sigma_{k,\nu} C}\,w_{\eps,k,\nu} \rightarrow0$ in $L_{n,1}^2(D^k,E;\omega,h)$. Since $\chi_\eps(\psi_{k,\nu})f$ converges pointwise to $\chi_\eps(\psi)f$ on $D^k\setminus S$ and $\int_{D^k} \one_{\Omega_a}|f|_{\omega,h}^2 dV_\omega < +\infty$, it follows from the dominated convergence theorem that $\chi_\eps(\psi_{k,\nu})f$ $\rightarrow \chi_\eps(\psi)f$ in $L_{n,0}^2(D^k,E;\omega,h)$. In summary,
\begin{equation*}
	\chi_\eps(\psi_{k,\nu})f \rightarrow \chi_\eps(\psi)f, \quad \gamma_{\eps,k,\nu} \rightharpoonup \gamma_{\eps,k} \quad\text{and}\quad \sqrt{\sigma_{k,\nu} C}\,w_{\eps,k,\nu} \rightarrow0.
\end{equation*}
Since $\bar{\pd}$ is a closed operator, letting $\nu\rightarrow+\infty$, we conclude that
$$ \bar{\pd}\big( \chi_\eps(\psi)f - \gamma_{\eps,k} \big) = 0 $$
on $D^k$ in the sense of distribution. After a modification on a set of zero measure, we obtain a holomorphic section
$$ F_{\eps,k}:=\chi_\eps(\psi)f-\gamma_{\eps,k} \in \Gamma(D^k,K_\Omega\otimes E). $$

We need to estimate the $L^2$ norm of $\gamma_{\eps,k}$. Since $S_{k,\nu}$ and $S$ have zero measure, they are negligible in the following arguments. On $D^k\setminus S$, we have
$$ \lim_{\nu\rightarrow+\infty} c(v_\eps(\psi_{k,\nu}))=c(v_\eps(\psi)) \quad\text{and}\quad 0 < c(v_\eps(\psi_{k,\nu})) \leq \max_{[a-b/2, A_k]} c < +\infty. $$
Since $\gamma_{\eps,k,\nu}\rightharpoonup\gamma_{\eps,k}$ in $L_{n,0}^2(D^k,E;\omega,h)$, it follows from Lemma \ref{Lemma:WeakLim} that
\begin{equation*}
	\sqrt{c(v_\eps(\psi_{k,\nu}))}\gamma_{\eps,k,\nu} \rightharpoonup \sqrt{c(v_\eps(\psi))}\gamma_{\eps,k} \quad\text{in}\quad L_{n,0}^2(D^k,E;\omega,h).
\end{equation*}
Recall that, $\Phi_{k,\nu}=\varphi_{k,\nu}+\psi_{k,\nu}$ is decreasing in $\nu$. Let $\nu_0\in\NN_+$ be fixed for the moment. By the inequality \eqref{Eq:EstSol}, for any $\nu\geq\nu_0$,
\begin{align*}
	&\, \int_{D^k\setminus S_{k,\nu_0}} |\sqrt{c(v_\eps(\psi_{k,\nu}))} \gamma_{\eps,k,\nu}|_{\omega,h}^2 e^{-\varphi_{k,\nu_0}-\psi_{k,\nu_0}} dV_\omega \\
	\leq &\, \int_{D^k\setminus S_{k,\nu}} v_\eps''(\psi_{k,\nu}) |f|_{\omega,h}^2  e^{-\varphi_{k,\nu}-\psi_{k,\nu}-u(v_\eps(\psi_{k,\nu}))} dV_\omega \leq Q_k.
\end{align*}
According to Lemma \ref{Lemma:WeakLim}, $\sqrt{c(v_\eps(\psi_{k,\nu}))} \gamma_{\eps,k,\nu} \rightharpoonup \sqrt{c(v_\eps(\psi))} \gamma_{\eps,k}$ in
$$ L_{n,0}^2(D^k\setminus S_{k,\nu_0},E; \omega,h, e^{-\varphi_{k,\nu_0}-\psi_{k,\nu_0}} dV_\omega). $$
Then it follows from the equation \eqref{Eq:LimRHS} that
\begin{align*}
	&\, \int_{D^k\setminus S_{k,\nu_0}} |\sqrt{c(v_\eps(\psi))} \gamma_{\eps,k}|_{\omega,h}^2 e^{-\varphi_{k,\nu_0}-\psi_{k,\nu_0}} dV_\omega \\
	\leq &\, \varliminf_{\nu\rightarrow+\infty} \int_{D^k\setminus S_{k,\nu_0}} |\sqrt{c(v_\eps(\psi_{k,\nu}))} \gamma_{\eps,k,\nu}|_{\omega,h}^2 e^{-\varphi_{k,\nu_0}-\psi_{k,\nu_0}} dV_\omega \\
	\leq &\, \int_{D^k} v_\eps''(\psi) |f|_{\omega,h}^2 e^{-\varphi-\psi-u(v_\eps(\psi))} dV_\omega \leq Q_k.
\end{align*}
Letting $\nu_0\to+\infty$, we have
\begin{equation}\label{Eq:EstGamma}
\begin{aligned}
	&\, \int_{D^k} |\gamma_{\eps,k}|_{\omega,h}^2 e^{-\varphi-\psi}c(v_\eps(\psi))dV_\omega \\
	\leq &\, \int_{D^k} v_\eps''(\psi) |f|_{\omega,h}^2 e^{-\varphi-\psi-u(v_\eps(\psi))} dV_\omega \leq Q_k.
\end{aligned}
\end{equation}

Since $F_{\eps,k}=\chi_\eps(\psi)f-\gamma_{\eps,k}$, it follows that
\begin{equation*}
	\int_{D^k} |F_{\eps,k}-\chi_\eps(\psi)f|_{\omega,h}^2 e^{-\varphi-\psi}dV_\omega \leq \frac{1}{\min_{[a-b/2,A_k]}c} Q_k < +\infty.
\end{equation*}
On the other hand,
\begin{equation*}
	\int_{D^k\cap\Omega_a} |f-\chi_\eps(\psi)f|_{\omega,h}^2 e^{-\varphi-\psi}dV_\omega
	\leq e^{-a+b} \int_{D^k\cap\Omega_a} |f|_{\omega,h}^2 e^{-\varphi}dV_\omega < +\infty.
\end{equation*}
As
$$ F_{\eps,k}-f = (F_{\eps,k}-\chi_\eps(\psi)f) - (f-\chi_\eps(\psi)f), $$
we conclude that
\begin{equation} \label{Eq:EqualwrtCalI}
	F_{\eps,k}|_{D^k\cap\Omega_a} - f|_{D^k\cap\Omega_a} \in \Gamma(D^k\cap\Omega_a, \calO(K_\Omega\otimes E) \otimes\calI(\varphi+\psi)).
\end{equation}

\textit{\bfseries Step 5: let $\eps\to0$ and $k\to+\infty$.}

Recall that, $\psi<A_k$ and $\varphi<B_k$ on $D^k$. By the inequality \eqref{Eq:EstGamma},
\begin{equation*}
	\int_{D^k} |F_{\eps,k}-\chi_\eps(\psi)f|_{\omega,h}^2 dV_\omega \leq \frac{\exp(A_k+B_k)}{\min_{[a-b/2,A_k]}c} Q_k < +\infty.
\end{equation*}
On the other hand,
\begin{equation*}
	\int_{D^k} |\chi_\eps(\psi)f|_{\omega,h}^2 dV_\omega \leq \exp(B_k) \int_{D^k\cap\Omega_a} |f|_{\omega,h}^2 e^{-\varphi} dV_\omega < +\infty.
\end{equation*}
Therefore, for fixed $k\in\NN_+$, $\{F_{\eps,k}\}_\eps$ is a bounded family in $A^2(D^k,K_\Omega\otimes E)$. By Montel's theorem, there exists a sequence $\{F_{\eps_j,k}\}_j$ (with $\eps_j\searrow0$) that converges uniformly on any compact subset of $D^k$ to some $F_k\in\Gamma(D^k,K_\Omega\otimes E)$. By \eqref{Eq:EqualwrtCalI},
\begin{equation*}
	F_k|_{D^k\cap\Omega_a} - f|_{D^k\cap\Omega_a} \in \Gamma(D^k\cap\Omega_a, \calO(K_\Omega\otimes E)\otimes\calI(\varphi+\psi)).
\end{equation*}

Notice that, $v_\eps''(\psi) e^{-\psi-u(v_\eps(\psi))} |f|_{\omega,h}^2 e^{-\varphi}$ is dominated by
$$ \frac{2}{b}e^{-a+b}e^{-u(a-b/2)} \one_{\{a-b<\psi<a\}} |f|_{\omega,h}^2 e^{-\varphi} \in L^1(D^k;dV_\omega). $$
Using Fatou's lemma, the inequality \eqref{Eq:EstGamma} and Lebesgue's dominated convergence theorem, we have
\begin{align*}
	&\, \int_{D^k} |F_k-\chi(\psi)f|_{\omega,h}^2 e^{-\varphi-\psi} c(v(\psi)) dV_\omega \\
	= &\, \int_{D^k} \lim_{j\rightarrow+\infty} |F_{\eps_j,k}-\chi_{\eps_j}(\psi)f|_{\omega,h}^2 e^{-\varphi-\psi} c(v_{\eps_j}(\psi)) dV_\omega \\
	\leq &\, \lim_{j\rightarrow+\infty} \int_{D^k} v_{\eps_j}''(\psi) e^{-\varphi-\psi-u(v_{\eps_j}(\psi))} |f|_{\omega,h}^2 dV_\omega \\
	= &\, \int_{D^k} \frac{1}{b}\one_{\{a-b<\psi<a\}} e^{-\varphi-\psi-u(v(\psi))} |f|_{\omega,h}^2 dV_\omega.
\end{align*}
By the definition of $u(t)$,
$$ e^{-u(v(\psi))} = \delta c(A) + \int_{v(\psi)}^A c(t) dt \leq \delta c(A) +  \int_{a-b/2}^A c(t)dt. $$
Then the above estimate implies
\begin{align*}
	&\, \int_{D^k} |F_k-\chi(\psi)f|_{\omega,h}^2 e^{-\varphi-\psi} c(v(\psi)) dV_\omega \\
	\leq &\, \frac{1}{b} \left( \delta c(A) + \int_{a-b/2}^A c(t)dt \right) \int_{\{a-b<\psi<a\}} |f|_{\omega,h}^2 e^{-\varphi-\psi} dV_\omega.
\end{align*}

By arguments similar to those above, for any $k_0\in\NN_+$, $\{F_k|_{D^{k_0}}\}_{k\geq k_0}$ is a bounded sequence in $A^2(D^{k_0},K_\Omega\otimes E)$. By Montel's theorem, there exists a subsequence of $\{F_k\}_k$ that converges uniformly on any compact subset of $\Omega$ to some holomorphic section $F\in\Gamma(\Omega,K_\Omega\otimes E)$. It is easy to see that
$$ F|_{\Omega_a} - f \in \Gamma(\Omega_a, \calO(K_\Omega\otimes E)\otimes\calI(\varphi+\psi)) $$
and
\begin{align*}
	&\, \int_\Omega |F-\chi(\psi)f|_{\omega,h}^2 e^{-\varphi-\psi}c(v(\psi)) dV_\omega \\
	\leq &\, \frac{1}{b} \left( \delta c(A) + \int_{a-b/2}^A c(t)dt \right) \int_{\{a-b<\psi<a\}} |f|_{\omega,h}^2 e^{-\varphi-\psi} dV_\omega.
\end{align*}
Therefore, we have proved Theorem \ref{Thm:Existence} in the case that $c(t)$ is smooth.

\textit{\bfseries Step 6: the case of non-smooth gain.}

Finally, we consider non-smooth $c\in\calG_A$. In this case, $A<+\infty$ and $c(t)$ is increasing. For simplicity, we may assume that $A=0$.

We choose a non-negative $\theta\in C_c^\infty(\RR)$ with $\supp\theta\subset(0,1)$ and $\int_\RR\theta(x)dx=1$. For any $\eps>0$, we define
$$ c_\eps(t) := \int_\RR\theta(x)c(e^{-\eps x}t)dx, \quad t\in(-\infty,0). $$
Clearly, $c_\eps(t)$ is increasing in $t$. Let $\tilde{c}(s):=c(-e^{-s})$ and $\tilde{c}_\eps(s):=c_\eps(-e^{-s})$, then the above equation reads as $\tilde{c}_\eps(s) = \int_\RR\theta(x)\tilde{c}(s+\eps x)dx$, $s\in\RR$. Therefore, $c_\eps(t)$ is smooth in $t$. Let $c^*(t):=\lim_{\tau\to t^+}c(\tau)$. Since $\supp\theta\subset(0,1)$ and $t<0$, it is clear that $c(t) \leq c^*(t) \leq c_\eps(t) \leq c(e^{-\eps}t)$. Consequently,
\begin{gather*}
	\varliminf_{t\rightarrow-\infty}c_\eps(t)e^{-t}>0, \quad \lim_{t\to0^-}c_\eps(t)=c(0), \quad \lim_{\eps\to0}c_\eps(t) = c^*(t), \\
	\int_{-\infty}^0c(t)dt \leq \int_{-\infty}^0c_\eps(t)dt \leq e^{\eps}\int_{-\infty}^0c(t)dt < +\infty.
\end{gather*}

By the conclusion of Step 5, for any $0<\eps<1$, there is a holomorphic section $F_\eps\in\Gamma(\Omega,K_\Omega\otimes E)$ satisfying
$$ F_\eps|_{\Omega_a}-f \in \Gamma(\Omega_a,\calO(K_\Omega\otimes E) \otimes \calI(\varphi+\psi)) $$
and
\begin{align*}
	&\, \int_\Omega |F_\eps-\chi(\psi)f|_{\omega,h}^2 e^{-\varphi-\psi}c_\eps(v(\psi)) dV_\omega \\
	\leq &\, \frac{1}{b} \left(\delta c(0) + \int_{a-b/2}^0c_\eps(t)dt\right) \int_{\{a-b<\psi<a\}} |f|_{\omega,h}^2e^{-\varphi-\psi} dV_\omega.
\end{align*}
Denote $I:=\int_{\{a-b<\psi<a\}} |f|_{\omega,h}^2e^{-\varphi-\psi} dV_\omega$. For any $D\Subset\Omega$, we have
\begin{gather*}
	\int_D |F_\eps-\chi(\psi)f|_{\omega,h}^2 dV_\omega
	\leq \frac{\exp(\sup_D\varphi + \sup_D\psi)}{c(a-b/2)} \frac{1}{b} \left(\delta c(0) + e^\eps \int_{-\infty}^0c(t)dt\right) I, \\
	\int_D |\chi(\psi)f|_{\omega,h}^2 dV_\omega \leq \exp(\sup_D\varphi) \int_{D\cap\Omega_a} |f|_{\omega,h}^2 e^{-\varphi}dV_\omega.
\end{gather*}
Consequently, $\int_D|F_\eps|_{\omega,h}^2dV_\omega$ is uniformly bounded.

By Montel's theorem, there is a sequence $\{F_{\eps_j}\}_j$ (with $\eps_j\searrow0$) that converges uniformly on any compact subset of $\Omega$ to some $F\in\Gamma(\Omega,K_\Omega\otimes E)$. It is clear that $F|_{\Omega_a}-f \in \Gamma(\Omega_a,\calO(K_\Omega\otimes E) \otimes \calI(\varphi+\psi))$. Since $\lim_{\eps\to0}c_\eps(t) = c^*(t)\geq c(t)$ and $\int_{a-b/2}^0c^*(t)dt = \int_{a-b/2}^0c(t)dt$, we know $F$ satisfies the desired estimate.

\section{Example: the optimal estimate} \label{Sec:Optimal}

In this section, we give examples showing that the estimate provided in Theorem \ref{Thm:NewOptExt} is optimal, which means that the constant $(\delta c(A) + \int_{-\infty}^Ac(t)dt) / \int_{-\infty}^ac(t)dt$ cannot be replaced by any smaller one.

Firstly, we consider the case of $\delta>0$. The following example is modified from \cite{GuanZhou2015}. Let $\Omega$ be the unit ball in $\CC^n$ and $(E,h)$ be the trivial line bundle over $\Omega$. Let $\delta>0$, $a<A$ and $c(t)$ be the same as in Theorem \ref{Thm:NewOptExt}. Given constants $\eps,s\in(0,1)$ and $\sigma\in\RR$ satisfying $e^\eps s<1$ and $a+2n\eps<\sigma<A$, we consider the following quasi-psh functions on $\Omega$:
\begin{gather*}
	\varphi = 2n(1+\delta^{-1}) \max\nolimits_\eps\{\log|z|,\log s\}, \\
	\psi = -2n \max\nolimits_\eps\{\log|z|,\log s\} + 2n\log|z| + \sigma < A.
\end{gather*}
Here, $\max_\eps$ is the regularized maximum function. (\textit{The reason why we use $\max_\eps$ instead of $\max$ is that $-\max\{\log|z|,\log s\}+\log|z| = \min\{\log|z|,\log s\}-\log s$ is NOT quasi-psh.}) Clearly, $\ddbar\varphi=:\rho\geq0$, $\ddbar\psi\geq-\frac{1}{1+1/\delta}\rho=:\gamma$ and
$$ \rho+t\gamma = \big(1-\tfrac{t}{1+1/\delta}\big)\rho \geq 0, \quad \forall t\in[1,1+\delta^{-1}). $$
Therefore, all the assumptions of Theorem \ref{Thm:NewOptExt} are satisfied.

By the definition of $\max_\eps$, if $|z|<e^{-\eps}s$, then
$$ \varphi(z)=2n(1+\delta^{-1})\log s \quad\text{and}\quad \psi(z)=2n\log(|z|/s)+\sigma, $$
if $e^\eps s<|z|<1$, then
$$ \varphi(z)=2n(1+\delta^{-1})\log|z| \quad\text{and}\quad \psi(z)=\sigma. $$
Since $a<\sigma-2n\eps$, it is clear that $\Omega_a := \{\psi<a\} = \{|z|<\exp(\frac{a-\sigma}{2n})s\}$.

Let $f\equiv1$ be a constant function on $\Omega_a$. Let $F\in\calO(\Omega)$ be the unique holomorphic function with minimal $L^2$-norm $\|F\|^2 := \int_\Omega |F|^2 e^{-\varphi-\psi}c(\psi)d\lambda$ such that $F|_{\Omega_a}-f \in \Gamma(\Omega_a,\calI(\varphi+\psi))$. Since $\calI(\varphi+\psi)_0 = \frakm_0$, the last condition is equivalent to  $F(0)=f(0)$. Since $\varphi,\psi$ and $\Omega$ have radial symmetry, it is easy to show that $F\equiv1$. We decompose the integral $\|F\|^2$ into three parts:
\begin{gather*}
	\|F\|^2 = \int_\Omega e^{-\varphi-\psi}c(\psi)d\lambda = \int_{\{|z|<e^{-\eps}s\}} + \int_{\{e^{-\eps}s\leq|z|\leq e^{\eps}s\}} + \int_{\{e^{\eps}s<|z|<1\}} \\ =: I_1 + I_2 + I_3.
\end{gather*}
Obviously, $I_2\geq0$. By direct computations,
\begin{gather*}
	I_1 = \frac{2\pi^n}{(n-1)!} \frac{e^{-\sigma}}{s^{2n/\delta}} \int_0^{e^{-\eps}s}  c\big(2n\log \tfrac{r}{s}+\sigma\big) \frac{dr}{r} = \frac{\pi^n}{n!} \frac{e^{-\sigma}}{s^{2n/\delta}} \int_{-\infty}^{\sigma-2n\eps} c(t)dt, \\
	I_3 = \frac{2\pi^n}{(n-1)!} c(\sigma)e^{-\sigma} \int_{e^\eps s}^1 \frac{1}{r^{1+2n/\delta}}  dr = \frac{\pi^n}{n!} \delta c(\sigma)e^{-\sigma} \left(\frac{1}{(e^\eps s)^{2n/\delta}}-1\right).
\end{gather*}
By similar computations,
\begin{gather*}
	\|f\|^2 = \int_{\Omega_a} e^{-\varphi-\psi}c(\psi)d\lambda = \frac{\pi^n}{n!} \frac{e^{-\sigma}}{s^{2n/\delta}} \int_{-\infty}^a c(t)dt.
\end{gather*}
Clearly, the uniform constant in Theorem \ref{Thm:NewOptExt} cannot be smaller than
\begin{equation*}
	\frac{\|F\|^2}{\|f\|^2} \geq \frac{\delta c(\sigma) (e^{-2n\eps/\delta}-s^{2n/\delta}) + \int_{-\infty}^{\sigma-2n\eps} c(t)dt} {\int_{-\infty}^ac(t)dt}.
\end{equation*}
Letting $\eps\to0$, $s\to0$ and $\sigma\to A$, we conclude that the uniform constant in Theorem \ref{Thm:NewOptExt} cannot be smaller than
\begin{equation*}
	\frac{\delta c(A) + \int_{-\infty}^Ac(t)dt} {\int_{-\infty}^a c(t)dt}.
\end{equation*}
Therefore, when $\delta>0$, the estimate provided in Theorem \ref{Thm:NewOptExt} is optimal.

The case of $\delta=0$ is easier. Let $a<A$ and $c(t)$ be the same as in Theorem \ref{Thm:NewOptExt}. Let $\Omega=\{|z|<\exp(\frac{A}{2n})\}$ be a ball in $\CC^n$ and $(E,h)$ be the trivial line bundle over $\Omega$. Let $\varphi\equiv0$ and $\psi=2n\log|z|<A$. Clearly, all the assumptions of Theorem \ref{Thm:NewOptExt} are satisfied with $\delta=0$. Let $f\equiv1$ be a constant function on $\Omega_a:=\{\psi<a\}$. By a similar reason, $F\equiv1$ is the unique holomorphic function on $\Omega$ with minimal $L^2$-norm $\|F\|^2 := \int_\Omega |F|^2 e^{-\varphi-\psi}c(\psi)d\lambda$ such that $F|_{\Omega_a}-f \in \Gamma(\Omega_a,\calI(\varphi+\psi))$. By direct computations,
\begin{equation*}
	\|f\|^2 = \frac{\pi^n}{n!} \int_{-\infty}^ac(t)dt \quad\text{and}\quad  \|F\|^2 = \frac{\pi^n}{n!} \int_{-\infty}^Ac(t)dt.
\end{equation*}
Therefore, when $\delta=0$, the estimate provided in Theorem \ref{Thm:NewOptExt} is also optimal.


\begin{thebibliography}{99}
\bibitem{BerndtssonSOC} Berndtsson, B.: The openness conjecture for plurisubharmonic functions, arXiv:1305.5781 (2013); \newblock in {\em Comp. Geom. and Dyn.}, pages 29-44, Abel Symposium 10, Springer, Cham, 2015.

\bibitem{Berndtsson2020} Berndtsson, B.: Lelong numbers and vector bundles. J. Geom. Anal. \textbf{30}(3), 2361-2376 (2020).

\bibitem{Blocki2013} B{\l}ocki, Z.: Suita conjecture and the Ohsawa-Takegoshi extension theorem. Invent. Math. \textbf{193}(1): 149-158 (2013).

\bibitem{Blocki2014} B{\l}ocki, Z.: A lower bound for the {B}ergman kernel and the {B}ourgain-{M}ilman inequality. In: \textit{Geometric aspects of functional analysis}, pp. 53-63. Springer (2014).

\bibitem{Demailly1982} Demailly, J.P.: Estimations {$L^2$} pour l'op\'erateur $\bar\partial$ d'un fibr\'e vectoriel holomorphe semi-positif au-dessus d'une vari\'et\'e k\"ahl\'erienne compl\`ete. Ann. Sci. \'{E}cole Norm. Sup. \textbf{15}(3), 457-511 (1982).

\bibitem{DemaillyICTP} Demailly, J.P.: Multiplier ideal sheaves and analytic methods in algebraic geometry. In: \textit{School on Vanishing Theorems and Effective Results in Algebraic Geometry} (Trieste, 2000). ICTP Lect. Notes, Vol. 6. Abdus Salam Int. Cent. Theoret. Phys., Trieste (2001).

\bibitem{DemaillyAppro} Demailly, J.P.: Regularization of closed positive currents of type $(1,1)$ by the flow of a Chern connection. In: \textit{Contributions to complex analysis and analytic geometry}, Aspects Math., E26, Friedr. Vieweg, Braunschweig, 105-126 (1994).
	
\bibitem{FJ} Favre, C.; Jonsson, M.: Valuations and multiplier ideals. J. Amer. Math. Soc. \textbf{18}, 655-684 (2005).

\bibitem{Guan2018arxiv} Guan, Q.A.: General concavity of minimal {$L^2$} integrals related to multiplier ideal sheaves, arXiv:1811.03261 (2018).

\bibitem{Guan2019} Guan, Q.A.: A sharp effectiveness result of Demailly's strong openness conjecture. Adv. Math. \textbf{348}, 51-80 (2019).

\bibitem{GuanMi} Guan, Q.A.; Mi, Z.T.: Concavity of minimal {$L^2$} integrals related to multiplier ideal sheaves. Peking Math. J. \textbf{6}, 393-457 (2023).

\bibitem{GuanMiYuan} Guan, Q.A.; Mi, Z.T.; Yuan, Z.: Concavity property of minimal {$L^2$} integrals with Lebesgue measurable gain II. Adv. Math. \textbf{450}, no.109766 (2024).

\bibitem{GuanZhou2012} Guan, Q.A.; Zhou, X.Y.: Optimal constant problem in the {$L^2$} extension theorem. C. R. Math.
Acad. Sci. Paris \textbf{350}, 753-756 (2012).

\bibitem{GuanZhou2015CN} Guan, Q.A.; Zhou, X.Y.: Optimal constant in an {$L^2$} extension problem and a proof of a conjecture of Ohsawa. Sci China Math \textbf{58}, 35-59 (2015).

\bibitem{GuanZhou2015} Guan, Q.A.; Zhou, X.Y.: A solution of an {$L^2$} extension problem with an optimal estimate and applications. Ann. of Math. \textbf{181}(3), 1139-1208 (2015).

\bibitem{GuanZhouSOC} Guan, Q.A.; Zhou, X.Y.: A proof of Demailly's strong openness conjecture. Ann. of Math. \textbf{182}(2), 605-616 (2015).

\bibitem{GuanZhouEff} Guan, Q.A.; Zhou, X.Y.: Effectiveness of Demailly's strong openness conjecture and related problems. Invent. Math. \textbf{202}, 635-676 (2015).

\bibitem{Hosono} Hosono, G.: The optimal jet {$L^2$} extension of Ohsawa-Takegoshi type. Nagoya Math. J. \textbf{239}, 153-172 (2020).

\bibitem{Jennane1978} Jennane, B.: Extension d'une fonction d\'{e}finie sur une sous-vari\'{e}t\'{e} avec contr\^{o}le de la croissance. S\'{e}minaire {P}ierre {L}elong-{H}enri {S}koda ({A}nalyse), {A}nn\'{e}e 1976/77, pp. 126-133. Springer, Berlin (1978).

\bibitem{JM} Jonsson, M.; Musta\c{t}\u{a}, M.: Valuations and asymptotic invariants for sequences of ideals. Ann. Inst. Fourier (Grenoble) \textbf{62}, 2145-2209 (2012).

\bibitem{LiuXuJFA} Liu, Z.; Xu, W.: Characterizations of Griffiths positivity, pluriharmonicity and flatness. J. Funct. Anal. \textbf{287}(7), no. 110532 (2024).

\bibitem{MV} McNeal, Jeffery D.; Varolin, Dror: Analytic inversion of adjunction:  $L^2$  extension theorems with gain. 
Ann. Inst. Fourier (Grenoble) 57 (2007), no. 3, 703-718.

\bibitem{OhsawaBook} Ohsawa, T.: \textit{{$L^2$} approaches in several complex variables, towards the Oka-Cartan theory with precise bounds}, second edition. Springer (2018).

\bibitem{OT1987} Ohsawa, T.; Takegoshi, K.: On the extension of {$L^2$} holomorphic functions. Math. Z. \textbf{195}(2), 197-204 (1987).

\bibitem{XuZhouMA} Xu, W.; Zhou, X.Y.: Optimal {$L^2$} extensions of openness type. Math. Ann. \textbf{390}(1), 1249-1307 (2024).

\bibitem{Zh} Zhou, X.Y.: A survey on {$L^2$} extension problem. In: \textit{Complex geometry and dynamics}, volume 10,  Abel Symp., pp. 291-309. Springer, Cham (2015).
	
\bibitem{ZhouZhu2018} Zhou, X.Y.; Zhu, L.F.: An optimal {$L^2$} extension theorem on weakly pseudoconvex K\"ahler manifolds. J. Differential Geom. {\bf 110}(1), 135-186 (2018).
    
\bibitem{ZhouZhu2022} Zhou, X.Y.; Zhu, L.F.: Extension of cohomology classes and holomorphic sections defined on subvarieties. J. Algebraic Geometry \textbf{31}, 137-179 (2022).

\bibitem{ZGZ} Zhu, L.F.; Guan, Q.A.; Zhou, X.Y.: On the {O}hsawa-{T}akegoshi {$L^2$} extension theorem and the {B}ochner-{K}odaira identity with non-smooth twist factor. J. Math. Pures Appl. {\bf 97}(6), 579-601 (2012).

\end{thebibliography}
\end{document}